\documentclass[10pt,reqno]{amsart}

\usepackage[utf8]{inputenc}
\usepackage{amsmath,amssymb,amsthm,mathtools}
\usepackage[letterpaper,margin=1in]{geometry}
\usepackage{enumitem}
\usepackage{microtype}
\usepackage{needspace}
\usepackage[hidelinks]{hyperref}

\setlist[enumerate,1]{label=\textup{(\arabic*)},leftmargin=*,itemsep=2pt}
\allowdisplaybreaks[1]

\theoremstyle{plain}
\newtheorem{theorem}{Theorem}[section]
\newtheorem{lemma}[theorem]{Lemma}
\newtheorem{proposition}[theorem]{Proposition}
\newtheorem{corollary}[theorem]{Corollary}
\theoremstyle{definition}

\theoremstyle{remark}
\newtheorem{remark}[theorem]{Remark}
\newtheorem{example}[theorem]{Example}

\DeclareMathOperator{\Id}{Id}
\DeclareMathOperator{\Var}{var}
\DeclareMathOperator{\Span}{span}
\newcommand{\Idz}{\Id^{z}}
\newcommand{\UT}{\operatorname{UT}}
\newcommand{\vs}{\dotplus}
\newcommand{\Teq}{\sim_T}

\newcommand{\aug}{\alpha}

\usepackage{comment}

\usepackage{xcolor}
\usepackage{tikz}
\definecolor{verdeescuro}{HTML}{006400}

\newcommand{\red}{\color{red}}

\newcommand{\black}{\color{black}}
\newcommand{\magenta}{\color{magenta}}

\newif\ifcomentarios
\comentariostrue 

\ifcomentarios
  \usepackage{soul}
  \usepackage{zref-savepos,zref-abspage}
  \usepackage{tcolorbox}
  \tcbuselibrary{skins,breakable}
  \sethlcolor{yellow!35}

  \makeatletter
  \zref@addprop{savepos}{abspage}
  \newcommand*{\paginadocomentario}[1]{%
    \zref@extractdefault{#1}{abspage}{0}%
  }
  \makeatother

  \ExplSyntaxOn
  \int_new:N \g_comentarios_numero_int
  \seq_new:N \g_comentarios_pendentes_seq
  \seq_new:N \l_comentarios_margem_seq
  \prop_new:N \g_comentarios_ajuste_prop
  \fp_new:N \l_comentarios_escala_fp
  \dim_new:N \l_comentarios_altura_total_dim
  \dim_new:N \l_comentarios_espaco_dim
  \dim_new:N \l_comentarios_reserva_dim
  \dim_new:N \l_comentarios_limite_dim
  \dim_new:N \l_comentarios_topo_dim
  \dim_new:N \l_comentarios_ponta_dim
  \dim_new:N \l_comentarios_cotovelo_dim

  \NewDocumentCommand{\comentario}{O{0pt} m m +m}
    {
      \hl{#3}
      \int_gincr:N \g_comentarios_numero_int
      \zsavepos{comentario-\int_use:N \g_comentarios_numero_int}
      \exp_args:Ne \comentarios_registrar:nnn
        {\int_use:N \g_comentarios_numero_int} {#1} {\textbf{#2.}~#4}
    }

  \cs_new_protected:Npn \comentarios_registrar:nnn #1#2#3
    {
      \seq_gput_right:Nn \g_comentarios_pendentes_seq {#1}
      \prop_gput:Nne \g_comentarios_ajuste_prop {#1} {\dim_eval:n {#2}}
      \box_new:c {g_comentarios_#1_box}
      \vbox_gset:cn {g_comentarios_#1_box}
        {
          \hsize=\dim_eval:n {\marginparwidth-6pt}\relax
          \parindent=0pt\relax
          \parskip=0pt\relax
          \footnotesize\raggedright
          \noindent #3\par
        }
    }

  \NewDocumentEnvironment{comentariobloco}{O{0pt} m +m +b}
    {
      \int_gincr:N \g_comentarios_numero_int
      \exp_args:Ne \comentarios_bloco:nnnn
        {\int_use:N \g_comentarios_numero_int} {#1} {\textbf{#2.}~#3} {#4}
    }
    {}

  \cs_new_protected:Npn \comentarios_bloco:nnnn #1#2#3#4
    {
      \comentarios_registrar:nnn {#1} {#2} {#3}
      \begin{tcolorbox}
        [
          enhanced~jigsaw, breakable,
          colback=yellow!10, colframe=orange!60!black,
          boxrule=.45pt, arc=2pt, boxsep=0pt,
          left=6pt, right=6pt, top=5pt, bottom=5pt,
          before~skip=6pt, after~skip=6pt,
          overlay~unbroken~and~first={
            \node[inner~sep=0pt, outer~sep=0pt]
              at ([yshift=-9pt]frame.north~\int_if_odd:nTF {#1}{east}{west})
              {\zsavepos{comentario-#1}};
          }
        ]
        #4
      \end{tcolorbox}
    }

  \cs_new:Npn \comentarios_altura:n #1
    {\box_ht:c {g_comentarios_#1_box}+\box_dp:c {g_comentarios_#1_box}+6pt}

  \cs_new_protected:Npn \comentarios_pagina:
    {
      \seq_set_filter:NNn \l_comentarios_margem_seq \g_comentarios_pendentes_seq
        {
          \int_compare_p:n
            {\paginadocomentario{comentario-##1}=\ReadonlyShipoutCounter}
        }
      \seq_if_empty:NF \l_comentarios_margem_seq
        {
          \begin{tikzpicture}[overlay]
            \comentarios_margem:nn {1} {west}
            \comentarios_margem:nn {0} {east}
          \end{tikzpicture}
        }
    }

  \cs_new_protected:Npn \comentarios_margem:nn #1#2
    {
      \group_begin:
      \seq_set_filter:NNn \l_comentarios_margem_seq \l_comentarios_margem_seq
        {\int_compare_p:n {\int_mod:nn {##1}{2}=#1}}
      \seq_if_empty:NF \l_comentarios_margem_seq
        {
          \seq_sort:Nn \l_comentarios_margem_seq
            {
              \int_compare:nNnTF
                {\zposy{comentario-##1}} < {\zposy{comentario-##2}}
                {\sort_return_swapped:} {\sort_return_same:}
            }

          \dim_zero:N \l_comentarios_altura_total_dim
          \seq_map_inline:Nn \l_comentarios_margem_seq
            {\dim_add:Nn \l_comentarios_altura_total_dim {\comentarios_altura:n {##1}}}
          \dim_set:Nn \l_comentarios_espaco_dim
            {\dim_min:nn {6pt} {(\paperheight-24pt)/(2*\seq_count:N \l_comentarios_margem_seq)}}
          \dim_set:Nn \l_comentarios_reserva_dim
            {\l_comentarios_espaco_dim*(\seq_count:N \l_comentarios_margem_seq-1)}
          \fp_set:Nn \l_comentarios_escala_fp
            {
              min(1, \dim_to_fp:n {\paperheight-24pt-\l_comentarios_reserva_dim}
                  / \dim_to_fp:n {\l_comentarios_altura_total_dim})
            }
          \dim_add:Nn \l_comentarios_reserva_dim
            {\fp_to_dim:n {\l_comentarios_escala_fp*\dim_to_fp:n {\l_comentarios_altura_total_dim}}}
          \dim_set:Nn \l_comentarios_limite_dim {12pt}

          \dim_set:Nn \l_comentarios_ponta_dim {1in+\hoffset+\oddsidemargin}
          \int_compare:nNnTF {#1} = {1}
            {
              \dim_add:Nn \l_comentarios_ponta_dim {\textwidth+\marginparsep}
              \dim_set:Nn \l_comentarios_cotovelo_dim {\l_comentarios_ponta_dim-5pt}
            }
            {
              \dim_sub:Nn \l_comentarios_ponta_dim {\marginparsep}
              \dim_set:Nn \l_comentarios_cotovelo_dim {\l_comentarios_ponta_dim+5pt}
            }
          \seq_map_inline:Nn \l_comentarios_margem_seq
            {\comentarios_desenhar:nn {##1} {#2}}
        }
      \group_end:
    }

  \cs_new_protected:Npn \comentarios_desenhar:nn #1#2
    {
      \dim_set:Nn \l_comentarios_topo_dim
        {
          \dim_max:nn {\l_comentarios_limite_dim}
            {
              \dim_min:nn {\paperheight-12pt-\l_comentarios_reserva_dim}
                {\paperheight-\zposy{comentario-#1}sp-8pt
                  +\prop_item:Nn \g_comentarios_ajuste_prop {#1}}
            }
        }
      \node [anchor=north~#2,inner~sep=3pt,outer~sep=0pt,
        draw,rounded~corners=3pt,fill=yellow!35,
        scale=\fp_use:N \l_comentarios_escala_fp]
        (balao-#1) at (\l_comentarios_ponta_dim,-\l_comentarios_topo_dim)
        {\box_use:c {g_comentarios_#1_box}};
      \draw [->,thin,orange!70!black]
        (\zposx{comentario-#1}sp,\dim_eval:n {\zposy{comentario-#1}sp-\paperheight-2pt})
        --++(0,-.15pt) -| (\l_comentarios_cotovelo_dim,0pt |- balao-#1.#2)
        --(balao-#1.#2);
      \dim_set:Nn \l_comentarios_altura_total_dim
        {\fp_to_dim:n {\l_comentarios_escala_fp*\dim_to_fp:n {\comentarios_altura:n {#1}}}
          +\l_comentarios_espaco_dim}
      \dim_set:Nn \l_comentarios_limite_dim
        {\l_comentarios_topo_dim+\l_comentarios_altura_total_dim}
      \dim_sub:Nn \l_comentarios_reserva_dim {\l_comentarios_altura_total_dim}
    }

  \AddToHook{shipout/foreground}{\put(0,0){\comentarios_pagina:}}
  \ExplSyntaxOff
\else
  \NewDocumentCommand{\comentario}{O{0pt} m m +m}{#3}
  \NewDocumentEnvironment{comentariobloco}{O{0pt} m +m +b}{#4}{}
\fi

\title[Central and proper central codimensions: polynomial growth and stable multiplicities]
{Central and proper central codimensions: \\ polynomial growth and stable multiplicities}
\author{Wesley Quaresma Cota${}^{1,*}$}
\author{Filiphe Veiga${}^2$}
\dedicatory{\normalfont\footnotesize\itshape
${}^1$Instituto de Matemática, Estatística e Ciência da Computação, USP, Rua do Mat\~ao 1010, 05508-090, S\~ao Paulo, Brazil \\ ${}^2$Departamento de Matemática, UFC, Campus do Pici, Bloco 914, 60455-760, Fortaleza, Ceará, Brazil.}
\thanks{E-mail addresses: \texttt{wesleyqc@ime.usp.br${}^1$} and \texttt{filiphx@mat.ufc.br${}^2$}.}
\thanks{\footnotesize $^1$ Supported by FAPESP, grants~2024/14914-9, 2025/05699-0 and 2026/06588-0.}
\thanks{\footnotesize $^2$ Supported by Instituto Serrapilheira.}
\thanks{\footnotesize $^{*}$ Corresponding author}
\date{}

\begin{document}

\begin{abstract}
In the space of multilinear polynomials in $n$ variables modulo the identities of an associative algebra, the classes of polynomials that take all their values in the center form a subspace. The ordinary and proper central codimensions are the dimensions of the whole space and its subspace, respectively. Subtracting the latter from the former gives the central codimension. For PI-algebras in characteristic zero, we prove that an $O(n^k)$ bound on either of the two central sequences implies that it eventually agrees
with a polynomial over $\mathbb Q$ of degree at most $k$. The corresponding cocharacters eventually involve only partitions with at most $k$ boxes below the first row, and their multiplicities stabilize for fixed lower rows. Each polynomially bounded sequence
either vanishes eventually or has the asymptotic form $Cn^t$ proposed by Regev, with $C$ positive and rational and $t$ a nonnegative integer.

At ordinary PI-exponent one, the ratio of central to ordinary codimensions converges to a rational number, establishing the proposed extension of Regev's convergence conjecture in this case.
For nonzero eventual polynomials, the ordinary degree minus the central degree takes exactly the values $0$, $1$ and $2$. We classify the varieties with linearly bounded proper central codimensions, which are eventually zero or one, and obtain the
quadratically bounded classifications for unital algebras and for Lie nilpotent algebras.
\end{abstract}

\maketitle

\section{Introduction}
How many polynomials take all their values in the center of an
associative algebra $A$? For full matrix algebras, the first question
was whether there are any such polynomials with a nonzero value.
Formanek and Razmyslov independently answered this question, posed
by Kaplansky, by constructing proper central polynomials
\cite{Formanek1972,Razmyslov1973}. Once existence is established,
one can ask how the number of independent central polynomials grows
with the number of variables.

The ordinary codimensions, introduced by Regev~\cite{Regev1972},
provide the setting for this count. The space of multilinear
polynomials in $n$ variables modulo the identities of $A$ has
dimension $c_n(A)$, the \emph{ordinary codimension}. The classes
of polynomials taking only central values form a subspace, whose
dimension $\delta_n(A)$ is the \emph{proper central codimension}.
Its codimension in the full multilinear quotient is the
\emph{central codimension} $c_n^z(A)=c_n(A)-\delta_n(A)$. Regev
introduced these two sequences in~\cite{Regev2016}. Throughout,
we work over a field $F$ of characteristic zero and allow
associative PI-algebras with or without a unit.

Regev~\cite{Regev2016} proposed that, for full matrix algebras, the
proper central codimensions are asymptotic to $Cn^t d^n$, with
$C>0$, $t\in\tfrac12\mathbb Z$, and $d$ a positive integer. Berele
and Regev~\cite{BR2018} established this asymptotic form for full
matrix algebras. Regev also suggested that it should hold more
generally. Giambruno and Zaicev~\cite{GZ1999,GZ2018,GZ2019} proved
that the $n$th roots of $c_n(A)$, $c_n^z(A)$, and $\delta_n(A)$
converge to nonnegative integers, denoted by $\exp(A)$,
$\exp^z(A)$, and $\exp^\delta(A)$, respectively. Their bounds
separate polynomially bounded growth from exponential growth.
Giambruno, La Mattina and Polcino Milies~\cite{GLPM2024} identified
the three minimal varieties with exponential proper central growth.
The general asymptotic problem asks for finer information, including
the power of $n$ and the leading constant.

We determine the form of both central sequences throughout the
polynomially bounded range. An $O(n^k)$ bound on either $\delta_n(A)$
or $c_n^z(A)$ implies that the corresponding sequence agrees, for all
sufficiently large $n$, with a polynomial over $\mathbb Q$ of degree
at most $k$ (Corollaries~\ref{cor:eventual-polynomial-proper-central}
and~\ref{cor:eventual-polynomial-central}). The hypothesis on
$\delta_n(A)$ concerns the proper central codimensions alone and
allows exponential growth of the ordinary codimensions. In
particular, when the corresponding exponent is one, the eventual
polynomial is nonzero and the sequence is asymptotic to $Cn^t$,
with $C$ positive and rational and $t$ a nonnegative integer.
This gives Regev's predicted asymptotic form at proper central
exponent one and its analogue at central exponent one. The eventual
polynomial formulas parallel Drensky's result on ordinary
codimensions of unitary algebras
\cite[Theorem~4.3.12(ii) and Exercise~8.2.5]{Drensky}.

The polynomial formulas come from stabilization in the
representations of $S_n$ obtained by permuting the variables.
For proper central codimensions, the bound $\delta_n(A)=O(n^k)$
is equivalent to the following decomposition for all sufficiently
large $n$:
\[
 \chi_n^\delta(A)=
 \sum_{r=0}^{k}\ \sum_{\mu\vdash r} z_\mu\,\chi_{(n-r,\mu)},
\]
where the multiplicities $z_\mu$ are independent of $n$. Thus the
possible shapes below the first row lie in a fixed finite set,
and the multiplicity attached to each shape stabilizes as the
first row grows. The central cocharacters satisfy the analogous
equivalence. These results extend the stabilization phenomenon
proved by Gordienko for ordinary cocharacters at PI-exponent one
\cite{Gordienko2008}. In the proper central case, Kemer's
representability theorem and the description of the proper central
exponent give uniform bounds on the multiplicities
\cite{Kemer1991,LMR}. Since multiplication by a new variable can
destroy centrality, we use substitutions that preserve it to show
that the bounded multiplicities are eventually nondecreasing.

How much does passing from ordinary to central codimensions change
the degree of growth? Giambruno and Zaicev~\cite{GZ2019} proved
that $c_n(A)$ and $c_n^z(A)$ are polynomially bounded
simultaneously. For basic algebras, Aljadeff, Janssens and
Karasik~\cite{AJK2017} computed the power of $n$ in ordinary
codimension growth from the semisimple quotient and the nilpotency
index of the radical. We compare the ordinary and central sequences
directly by proving that, for every $n\geq3$,
\[
 c_n(A)\leq 1+n\,c_{n-1}^z(A)+\binom n2 c_{n-2}^z(A).
\]
Since $c_n^z(A)\leq c_n(A)$, the ordinary degree exceeds the
central degree by at most two whenever both eventual polynomials
are nonzero. All three differences $0$, $1$, and $2$ occur.

This comparison also quantifies the convergence of the ratio
$c_n^z(A)/c_n(A)$. Regev conjectured its convergence for full matrix
algebras and suggested the same for more general algebras
\cite{Regev2016}. Berele and Regev established the matrix case
\cite{BR2018}. We prove that the ratio has a rational limit for
every nonnilpotent algebra with polynomially bounded ordinary
codimensions. If $c_n^z(A)$ is nonzero for arbitrarily large $n$,
the ratio is asymptotic to $Cn^{-j}$ for some positive rational
$C$ and $j\in\{0,1,2\}$ (Corollary~\ref{cor:regev-ratio}).

For proper central codimensions, a comparison with ordinary
codimensions is available under Lie nilpotence. If $A$ satisfies
$[x_1,\ldots,x_{k+1}]=0$ for some $k\geq1$, we prove that
\[
 \delta_n(A)\leq c_n(A)\leq
 \sum_{j=0}^{k-1}\delta_{n+j}(A).
\]
Thus the two sequences are polynomially bounded simultaneously
and have the same polynomial degree whenever their eventual
polynomials are nonzero. This applies, in particular, to every
proper subvariety of the variety generated by the infinite
Grassmann algebra~\cite{LaMattina2007}.

Finally, we classify varieties with slow growth of proper central
codimensions. The corresponding classification for ordinary
codimensions is known up to quadratic growth~\cite{GLM,CMQ}, and
Cota, Ioppolo and Vieira classified the varieties with linearly
bounded central codimensions~\cite{CIV}. A linear bound on
$\delta_n(A)$ forces it to be eventually $0$ or $1$. Up to
PI-equivalence, the respective cases are $B\oplus N$ with
$\Idz(B)=\Id(B)$ and $F\oplus N$, where $N$ is nilpotent. Under a
quadratic bound, a nonzero unitary algebra either satisfies
$\Idz(A)=\Id(A)$ or is PI-equivalent to $F$ or $E_2$. For Lie
nilpotent algebras, the list up to PI-equivalence is $N$,
$F\oplus N$ and $E_2\oplus N$. In each setting, the possible
eventual sequences under a quadratic bound are $0$, $1$ and
$\binom n2$.

\section{Polynomial identities and proper central polynomials}
\label{sec:preliminaries}

Throughout this paper, $F$ denotes a field of characteristic zero, and
all algebras are associative $F$-algebras, not necessarily with an
identity element. An algebra with an identity element is called
unitary. We denote the Jacobson radical of an algebra $A$ by $J(A)$.

Let $F\langle X\rangle$ be the \emph{free
associative algebra} on $X=\{x_1,x_2,\ldots\}$ without identity. Its polynomials have zero constant term. When specializing a variable formally to $1$, we use the free algebra with an identity adjoined. A polynomial $f=f(x_1,\ldots,x_m)$ is a \emph{ polynomial identity} of $A$ if all its
evaluations on $A$ are zero. The set $\Id(A)$ of all polynomial identities of $A$ is a
$T$-ideal of $F\langle X\rangle$, that is, an ideal invariant under all endomorphisms of the
free algebra. An algebra $A$ is called a \emph{PI-algebra} if
$\Id(A)\ne\{0\}$. We assume that all algebras under consideration are PI-algebras.

We write \(A\sim_T B\) and say that \(A\) and \(B\) are \emph{PI-equivalent} if \(\operatorname{Id}(A)=\operatorname{Id}(B)\). We write
$\mathcal{V}=
 \Var(A)$ for the variety of all \(F\)-algebras \(B\) satisfying $\textnormal{Id}(A)\subseteq \textnormal{Id}(B)$.

Commutators are left-normed:
\[
 [x]=x,\quad [x_1,x_2]=x_1x_2-x_2x_1
 \quad\mbox{ and }\quad 
 [x_1,\ldots,x_r]=[[x_1,\ldots,x_{r-1}],x_r].
\]
A polynomial is a \emph{central polynomial} on $A$ if all its values lie in the center $Z(A)=\{a\in A\mid ab=ba\text{ for every }b\in A\}$ of $A$.
The space of such polynomials is denoted by $\Idz(A)$. It is a $T$-space, namely a vector subspace of $F\langle X\rangle$ invariant under all
endomorphisms, and it contains $\Id(A)$. A central polynomial which
is not an identity is called a \emph{proper central polynomial}.

Let $f\in F\langle x_1,\ldots,x_m\rangle$. Since the variable
$x_{m+1}$ can be evaluated independently of $x_1,\ldots,x_m$, we have $f\in\Idz(A)$ if and only if $ [f,x_{m+1}]\in\Id(A).$ Thus PI-equivalent algebras have the same central polynomials.
In characteristic zero, both $\Id(A)$ and $\Idz(A)$ are determined
by their multilinear elements (see \cite{Drensky} and
\cite[Section~2]{Regev2016}).

For $n\geq1$, let $S_n$ denote the symmetric group on
$n$ elements. The space of multilinear polynomials of degree $n$
in $x_1,\ldots,x_n$ is
\[
 P_n=\Span_F\{x_{\sigma(1)}\cdots x_{\sigma(n)}\mid \sigma\in S_n\}.
\]
We consider the quotient spaces
\[
 P_n(A)=\frac{P_n}{P_n\cap\Id(A)},\qquad
 P_n^z(A)=\frac{P_n}{P_n\cap\Idz(A)},\qquad
 \Delta_n(A)=\frac{P_n\cap\Idz(A)}{P_n\cap\Id(A)}.
\]
Their dimensions, denoted by $c_n(A)$, $c_n^z(A)$ and $\delta_n(A)$, are the \emph{$n$th ordinary, central} and \emph{proper central
codimensions} of $A$, respectively.

Since $\Id(A)\subseteq\Idz(A)$, the natural surjection
$P_n(A)\to P_n^z(A)$ has kernel $\Delta_n(A)$. Taking dimensions
gives the relation of \cite[Lemma~2.2]{Regev2016},
\begin{equation}\label{eq:sum}
 c_n(A)=c_n^z(A)+\delta_n(A).
\end{equation}
All three sequences depend only on the PI-equivalence class of $A$.
The codimensions of a variety may therefore be computed using any
algebra that generates it.

For a nonnegative sequence $a_n$, we write $a_n=O(n^d)$ if
$a_n\leq C_0n^d$ for some $C_0>0$ and all sufficiently large $n$.
We write $a_n=\Theta(n^d)$ if also $a_n\geq c_0n^d$ eventually,
for some $c_0>0$. Since every codimension in a fixed degree is finite,
an eventual upper bound can be enlarged to hold for every $n\geq1$.

Here, we use the notation $\vs$ for a vector space decomposition of an algebra and
$\oplus$ for a direct sum of algebras.

We shall use the following elementary properties.

\begin{remark}\label{lem:basic}
Let $A,B$ be algebras and let $N$ be nilpotent with $N^s=\{0\}$.
Then
\begin{enumerate}
\item $\delta_n(A\oplus B)\leq\delta_n(A)+\delta_n(B)$ for every $n$;
\item $\delta_n(A\oplus N)=\delta_n(A)$ for every $n\geq s$;
\item if $Z(A)=\{0\}$, then $\delta_n(A)=0$ for every $n$.
\end{enumerate}
\end{remark}

We recall the standard extension properties; see
\cite[Proposition~1.2.16]{BKR2016} for commutative tensor extensions
and \cite{GZbook,LMR} for invariance of codimensions under extension
of the ground field.

Let $L/F$ be a field extension and set $A_L=A\otimes_F L$.
Ordinary, central and proper central codimensions are unchanged by
extension of scalars.
Moreover, if $C$ is a nonzero commutative unitary $F$-algebra, then
$C\otimes_F A\Teq A$.

Thus, when studying these codimensions, we may replace $A$ by $A_L$ and work over $L=\overline{F}$, the algebraic closure of $F$.

The \emph{Grassmann algebra} $E$ is the unitary associative
$F$-algebra generated by $e_1,e_2,\ldots$ subject to the relations
\[
 e_i^2=0 \quad \mbox{ and }\quad 
 e_j e_k=-e_k e_j,
\] for all $i,j,k\in \mathbb{N}$ with $j<k$. The ordered monomials $e_{i_1}\cdots e_{i_r}$ with
$i_1<\cdots<i_r$, including the empty product $1$ for $r=0$,
form an $F$-basis of $E$. In the canonical $\mathbb Z_2$-grading
$E=E_{\bar0}\vs E_{\bar1}$, the components $E_{\bar0}$ and
$E_{\bar1}$ are spanned by the basis monomials of even and odd
length, respectively.

Let $D=D_{\bar0}\vs D_{\bar1}$ be an associative $F$-superalgebra,
so that $D_\alpha D_\beta\subseteq D_{\alpha+\beta}$ for all
$\alpha,\beta\in\mathbb Z_2$. Its \emph{Grassmann envelope} is the
subalgebra of the ordinary tensor product $E\otimes_F D$ given by
\[
 E(D)=\bigl(E_{\bar0}\otimes_F D_{\bar0}\bigr)
       \vs\bigl(E_{\bar1}\otimes_F D_{\bar1}\bigr).
\]

If $L/F$ is a field extension, we regard any $L$-algebra $B$ as an $F$-algebra by restriction of scalars. We write $\Id_F(B)$ for the $T$-ideal of polynomials in $F\langle X\rangle$ that vanish
on $B$. This applies in particular to the Grassmann envelope $E_L(D)$ of an $L$-superalgebra $D$, formed over $L$ using $E_L=E\otimes_F L$.

Kemer's representability theorem for ordinary polynomial identities
\cite{Kemer1991} is the case $G=\{1\}$ of \cite[Theorem~1.3]{AKB2010}.

\begin{theorem}\label{thm:kemer-ordinary}
Let $A$ be an associative PI-algebra over a field $F$ of
characteristic zero. There exist a field extension $L/F$ and a
finite-dimensional $L$-superalgebra $D$ such that
$\Id_F(A)=\Id_F\bigl(E_L(D)\bigr).$
\end{theorem}

Both $T$-ideals are taken in
$F\langle X\rangle$, with $E_L(D)$ regarded as an $F$-algebra by restriction of scalars.

The symmetric group $S_n$ acts on $P_n$ by the rule
\[
 (\sigma\cdot f)(x_1,\ldots,x_n)
   =f(x_{\sigma(1)},\ldots,x_{\sigma(n)}).
\]
The map $FS_n\to P_n$ sending $\sigma$ to
$x_{\sigma(1)}\cdots x_{\sigma(n)}$ is an isomorphism of left
$FS_n$-modules. Since permutations preserve both identities and
central polynomials, the action extends to the three modules  $P_n(A)$, $P_n^z(A)$ and
$\Delta_n(A)$. Their characters are denoted by $\chi_n(A)$, $\chi_n^z(A)$ and
$\chi_n^\delta(A)$, respectively. They are called the \emph{ordinary,
central} and \emph{proper central cocharacters} of $A$.

For a partition $\lambda\vdash n$, denote by $S^\lambda$ the
irreducible $FS_n$-module of shape $\lambda$, and by $\chi_\lambda$
its character. Since $F$ has characteristic zero, the three modules
are completely reducible. We write
\[
\begin{aligned}
 \chi_n(A)=\sum_{\lambda\vdash n}m_\lambda(A)\chi_\lambda,\qquad 
 \chi_n^z(A)=\sum_{\lambda\vdash n}m_\lambda^z(A)\chi_\lambda,
 \qquad
 \chi_n^\delta(A)&=\sum_{\lambda\vdash n}m_\lambda^\delta(A)\chi_\lambda .
\end{aligned}
\]

These three sequences are related by
$\chi_n(A)=\chi_n^z(A)+\chi_n^\delta(A)$. Comparing the coefficients
of each irreducible character $\chi_\lambda$, we obtain
\[
 m_\lambda(A)=m_\lambda^z(A)+m_\lambda^\delta(A)
 \qquad\text{for every }\lambda\vdash n.
\]

In particular, $\chi_\lambda$ occurs in $\chi_n^\delta(A)$ precisely when $\Delta_n(A)$ contains a copy of $S^\lambda$. By semisimplicity,
this is equivalent to saying that some copy of $S^\lambda$ in $P_n$ contains a polynomial $f$ that is central on $A$ and nonzero modulo the identities of $A$. Its multiplicity is the number of such copies in an irreducible decomposition.

The degree $d_\lambda=\chi_\lambda(1)=\dim_F S^\lambda$ is given
by the hook-length formula \cite{James1978},
\[
 d_\lambda=\frac{n!}{\prod_{(i,j)\in\lambda}h_{ij}},
 \qquad h_{ij}=\lambda_i-j+\lambda'_j-i+1,
\]
where $\lambda'$ is the conjugate partition. Here \(h_{ij}\) is the number of boxes in the hook at \((i,j)\), including \((i,j)\) itself.

\begin{remark}
By \cite[Theorem~4.1.9]{GZbook}, the multiplicities in the ordinary
cocharacters are preserved under extension of scalars. The same holds
for the central and proper central cocharacters. \end{remark}

For a nonempty partition $\mu=(\mu_1,\ldots,\mu_\ell)\vdash r$ and
$n-r\geq\mu_1$, write $(n-r,\mu)=(n-r,\mu_1,\ldots,\mu_\ell).$ Thus $r$ is the number of boxes below the first row of the Young
diagram of $(n-r,\mu)$. For the empty partition $\varnothing\vdash0$,
we set $(n,\varnothing)=(n)$.

\begin{remark}\label{rem:degree-fixed-partition}
Fix $\mu\vdash r$. By the hook-length estimates in
\cite[proofs of Lemma~2.9 and Theorem~2.10]{CMQ}, for all
sufficiently large $n$ we have
$\frac{d_\mu}{2^{r+1}r!}\,n^r
 \leq d_{(n-r,\mu)} \leq n^r.$ Hence $d_{(n-r,\mu)}=\Theta(n^r)$.
\end{remark}

Taking degrees in the cocharacter
decompositions gives
\[
\begin{aligned}
 c_n(A)=\sum_{\lambda\vdash n}m_\lambda(A)d_\lambda,\qquad
 c_n^z(A)=\sum_{\lambda\vdash n}m_\lambda^z(A)d_\lambda,
 \qquad
 \delta_n(A)&=\sum_{\lambda\vdash n}m_\lambda^\delta(A)d_\lambda.
\end{aligned}
\]
Moreover, $S^\lambda$ occurs $d_\lambda$ times in the regular module
$P_n$. Since $P_n(A)$ is a quotient of $P_n$, we obtain
$$m_\lambda^\delta(A)\leq m_\lambda(A)\leq d_\lambda.$$

For $f \in P_n$, let $\alpha(f)$ denote the sum of its coefficients in the multilinear word basis.

Let $T$ be a Young tableau of shape $\lambda$, that is, a filling of
its diagram with $1,\ldots,n$, each used once. Write $R_T$ and $C_T$
for the subgroups of $S_n$ preserving each row and each column
setwise, respectively. In $FS_n$ put
\begin{equation} \label{essentialidempotent}
 a_T=\sum_{\sigma\in R_T}\sigma,\qquad
 b_T=\sum_{\tau\in C_T}\operatorname{sgn}(\tau)\tau,\qquad
 e_T=a_Tb_T.
\end{equation}
The element $e_T$ is an essential idempotent satisfying $e_T^2=h_\lambda e_T$, where
$h_\lambda=\prod_{(i,j)\in\lambda}h_{ij}=n!/d_\lambda$.
Thus $h_\lambda^{-1}e_T$ is a primitive idempotent and
$FS_n e_T$ affords $\chi_\lambda$ \cite[Chapter~2]{GZbook}.

\begin{proposition}[{\cite[Lemma~2.4.1]{GZbook}}] \label{prop:central-young-generator}
Let $\lambda\vdash n$ and fix a tableau $T$ of shape $\lambda$.
Then $m_\lambda^\delta(A)>0$ if and only if there exists
$q\in P_n\cap\Idz(A)$ such that
\begin{equation*} \label{eq:central-young-polynomial}
 e_Tq=a_Tb_Tq\notin\Id(A).
\end{equation*}
In this case the class of $e_Tq$ generates an irreducible submodule
of $\Delta_n(A)$ with character $\chi_\lambda$. Every irreducible
submodule of this type has a generator of this form.
\end{proposition}

Two polynomials arising from this construction will be used below.
With $q$ as in the proposition, put $p=b_Tq$. Then $p$ is central.
If $p$ were an identity, $a_Tp=e_Tq$ would also be an identity.
Since $\tau b_T=\operatorname{sgn}(\tau)b_T$ for $\tau\in C_T$, we have
\begin{equation}\label{eq:central-column-alternation}
 p\in(P_n\cap\Idz(A))-\Id(A)\quad \mbox{ and }\quad 
 \tau\cdot p=\operatorname{sgn}(\tau)p\quad \mbox{ for all }\tau\in C_T.
\end{equation}
Thus $b_Tq$ alternates in the variables of each column of $T$.
The generator $e_Tq=a_Tb_Tq$ is symmetric in the variables of
each row, since $\sigma a_T=a_T$ for every $\sigma\in R_T$.

\section{Comparisons with ordinary codimensions}
\label{sec:comparisons}

The identity \eqref{eq:sum} shows that both the central and the
proper central codimensions are bounded above by the ordinary
codimensions. A natural question is what restrictions the degree of polynomial growth
of the central or proper central codimensions imposes on the corresponding
degree for the ordinary codimensions. For the central codimensions,
we prove that $c_n^z(A)=O(n^d)$ implies $c_n(A)=O(n^{d+2})$.
A polynomial bound on the proper central codimensions does
not imply, in general, a polynomial bound on the ordinary codimensions. However, if $A$ satisfies a fixed Lie nilpotency identity, we prove that
$\delta_n(A)=O(n^d)$ implies $c_n(A)=O(n^d)$. 

We first record the linear map underlying both comparisons. For $m\geq1$,
define $\mathcal{L}_m:P_m(A)\rightarrow P_{m+1}(A)$ by
\begin{equation}\label{eq:comparison-map}
 f+(P_m\cap\Id(A))\longmapsto
 [f,x_{m+1}]+(P_{m+1}\cap\Id(A)).
\end{equation}
This map is well defined, since the commutator of an identity with a new
variable is again an identity. Moreover, 
\begin{equation}\label{eq:comparison-kernel}
 \ker \mathcal{L}_m=\Delta_m(A),\qquad
 \dim_F\ker \mathcal{L}_m=\delta_m(A),\qquad
 \dim_F\operatorname{im}\mathcal{L}_m=c_m^z(A).
\end{equation}

\begin{theorem}\label{thm:central-ordinary-comparison}
Let $A$ be an associative PI-algebra over $F$. Then, for every $n\geq3$,
\begin{equation}\label{eq:central-ordinary-comparison}
 c_n(A)\leq
 1+n\,c_{n-1}^z(A)+\binom n2c_{n-2}^z(A).
\end{equation}
\end{theorem}

\begin{proof}
We work in $P_n(A)$ and write polynomials also for their classes modulo
$P_n\cap\Id(A)$. For each $i$, let $P_{n,i}\cong P_{n-1}$ be the space of multilinear
polynomials in the variables $\{x_1, \ldots, x_n\}-\{x_i\}$. Define
\[
 \mathcal U_n=\sum_{i=1}^n
 \{[f,x_i]:f\in P_{n,i}\}\subseteq P_n(A).
\]
The sums of subspaces in this proof are not assumed to be direct.
The linear map
\[
 P_{n,i}\longrightarrow P_n(A),\qquad
 f\longmapsto [f,x_i]+(P_n\cap\Id(A))
\]
has kernel $P_{n,i}\cap\Idz(A)$. By \eqref{eq:comparison-kernel}, its image consequently has dimension
$c_{n-1}^z(A)$. Therefore
\begin{equation}\label{eq:comparison-U}
 \dim_F \mathcal U_n\leq n\,c_{n-1}^z(A).
\end{equation}

For distinct $i,j$, let $P_{n,i,j}\cong P_{n-2}$ be the space of multilinear polynomials in the $n-2$ variables $\{x_1, \ldots, x_n\}-\{x_i,x_j\}$. Since $[g,x_i]x_j$ is an identity whenever $g$ is central on $A$, the map $ P_{n,i,j}\rightarrow P_n(A)$ given by
\[g\mapsto [g,x_i]x_j+(P_n\cap\Id(A))
\]
has kernel containing $ P_{n,i,j}\cap\Idz(A)$.
By the rank–nullity theorem, its image has dimension at most
\[
 \dim_F P_{n,i,j}
 -\dim_F\bigl( P_{n,i,j}\cap\Idz(A)\bigr)
 =c_{n-2}^z(A),
\]
where the equality follows by renaming the $n-2$ variables. Moreover,
expansion of the commutators gives
\begin{equation}\label{eq:comparison-pairs}
 [g,x_i]x_j+[g,x_j]x_i
 =[gx_i,x_j]+[gx_j,x_i]\in \mathcal U_n.
\end{equation}
Both commutators on the right belong to $\mathcal U_n$, since
$gx_i\in  P_{n,j}$ and $gx_j\in P_{n,i}$. Set
\[
 \mathcal W_n=\mathcal U_n+
 \sum_{1\leq i<j\leq n}
 \{[g,x_i]x_j:g\in P_{n,i,j}\}.
\] 

Each of the $\binom n2$ image spaces in the sum over $i<j$ has
dimension at most $c_{n-2}^z(A)$. Together with
\eqref{eq:comparison-U}, this gives
\begin{equation}\label{eq:comparison-W}
 \dim_F \mathcal W_n\leq
 n\,c_{n-1}^z(A)+\binom n2c_{n-2}^z(A).
\end{equation} 

It remains to prove that $\dim_F(P_n(A)/\mathcal W_n)\leq1$.
Let $w=x_{i_1}\cdots x_{i_n}$ be a multilinear word and let $w'$
be the word obtained by moving its last variable to the front.
Then
\[
 w-w'=[x_{i_1}\cdots x_{i_{n-1}},x_{i_n}]\in\mathcal U_n.
\]
Repeating this move shows that every cyclic rotation of $w$ is
congruent to $w$ modulo $\mathcal U_n$.

Now take two words differing by an adjacent transposition,
\[
 u x_i x_j v\qquad\text{and}\qquad u x_j x_i v.
\]
By cyclic rotations, their difference is congruent modulo $\mathcal U_n$ to
$vu x_i x_j-vu x_j x_i$. Either $u$ or $v$ may be empty,
which means omission of the corresponding factors. The word $vu$ has length $n-2\geq1$ and belongs to $P_{n,i,j}$.
We have
\[
 vu x_i x_j-vu x_j x_i
 =[vu x_i,x_j]-[vu,x_j]x_i.
\]
The first term on the right belongs to $\mathcal U_n$, since
$vu x_i$ is multilinear in the variables other than $x_j$.
For the second term, if $j<i$, then $[vu,x_j]x_i\in\mathcal W_n$
by definition. If $i<j$, the same definition gives
$[vu,x_i]x_j\in\mathcal W_n$, and \eqref{eq:comparison-pairs} gives
\[
 [vu,x_i]x_j+[vu,x_j]x_i\in\mathcal U_n\subseteq\mathcal W_n.
\]
Subtracting $[vu,x_i]x_j$ shows that $[vu,x_j]x_i$ belongs to
$\mathcal W_n$ in this case as well. Thus the difference of the two
words belongs to $\mathcal W_n$. 

Since adjacent transpositions generate $S_n$, every multilinear word
is congruent to $x_1\cdots x_n$ modulo $\mathcal W_n$. The class of
$x_1\cdots x_n$ therefore spans $P_n(A)/\mathcal W_n$, so the quotient
has dimension at most one. Since
\[
 c_n(A)=\dim_F\mathcal W_n+\dim_F(P_n(A)/\mathcal W_n),
\]
the bound in \eqref{eq:comparison-W} gives \eqref{eq:central-ordinary-comparison}.
\end{proof}

Giambruno and Zaicev \cite[Theorem~3]{GZ2019} proved that the central codimensions of a PI-algebra $A$ grow polynomially if and only if its ordinary codimensions do. The preceding inequality shows more precisely that, for every $d\geq 0$, the bound $c_n^z(A)=O(n^d)$ implies $c_n(A)=O(n^{d+2})$.

\begin{corollary}\label{cor:central-polynomial-comparison}
Let $A$ be an associative PI-algebra over a field $F$ of characteristic zero and let $k\geq0$. If
$c_n^z(A)=O(n^k)$, then $c_n(A)=O(n^{k+2})$. In particular,
$c_n^z(A)$ is polynomially bounded if and only if $c_n(A)$ is
polynomially bounded. Moreover, if $c_n^z(A)=\Theta(n^k)$ and $c_n(A)=\Theta(n^d)$,
for some $k,d\geq0$, then $k\leq d\leq k+2.$
\end{corollary}

\begin{proof}
Choose $C_0>0$ and $n_0\geq1$ such that $c_m^z(A)\leq C_0m^k$
for $m\geq n_0$. For $n\geq n_0+2$,
Theorem~\ref{thm:central-ordinary-comparison} gives
\begin{align*}
 c_n(A)&\leq1+C_0n(n-1)^k+C_0\binom n2(n-2)^k\leq1+C_0n^{k+1}+\frac{C_0}{2}n^{k+2}
 \leq\left(1+\frac{3C_0}{2}\right)n^{k+2}.
\end{align*}
If $c_n(A)$ is polynomially bounded, then so is $c_n^z(A)$, since
$c_n^z(A)\leq c_n(A)$ for every $n$.

Under the stated $\Theta$-estimates, the inequality $c_n^z(A)\leq c_n(A)$
gives $k\leq d$, and the bound $c_n(A)=O(n^{k+2})$ gives
$d\leq {k+2}$. Hence $k\leq d\leq k+2$.
\end{proof}

\begin{example}\label{ex:central-comparison-sharp}\begin{enumerate}
    \item  Let $E_2$ be the unitary subalgebra of the Grassmann algebra with basis
$1,e_1,e_2,e_1e_2$ and relations
$e_1^2=e_2^2=0$, $e_2e_1=-e_1e_2$. The known ordinary and central codimension formulas
\cite[Theorems~4.1(2) and~4.4(1)-(2)]{CCNV2025}, give
\[
 c_n^z(E_2)=1,\quad
 c_n(E_2)=1+\binom n2\quad \mbox{ and }\quad 
 \delta_n(E_2)=\binom n2.
\] for all $n\geq 3$. Thus the difference of two in the polynomial degrees in
Corollary~\ref{cor:central-polynomial-comparison} is attained.
\item 
Let $A_7=FI_4+J(\UT_4(F))$, the algebra of upper triangular $4\times4$
matrices with constant diagonal. By \cite[Remark~3.7]{CN2026}, \(A_7\) is PI-equivalent to \(N_4\) in the notation of  \cite[Theorem 3.2(2) and Corollary 3.4(1)]{CCNV2025}, where its codimensions are given by
\[
 c_n^z(A_7)=1+\binom n2\quad 
\mbox{ and }\quad 
 c_n(A_7)=1+\binom n2+2\binom n3,
\] for all $n\geq 5$. 
Thus the polynomial degree difference between central and the ordinary
codimensions is one.
\item  Let $A_1=Fe_{11}+Fe_{12}\subseteq\UT_2(F)$. Since $Z(A_1)=\{0\}$, by \cite[Lemma 3]{GLM},
\[
 c_n^z(A_1)=c_n(A_1)=n
 \qquad\text{and}\qquad
 \delta_n(A_1)=0,
\] for all $n\geq 1$. Thus the ordinary and central codimensions both have degree one.
\end{enumerate}\end{example}

It is well known that the algebra $\UT_2(F)$ has no proper central polynomials. Then,
\[ c_n(\UT_2(F))=c_n^z(\UT_2(F))=2^{n-1}(n-2)+2\quad \mbox{ and }\quad 
 \delta_n(\UT_2(F))=0,
\] for all $n\geq 1$, see \cite[Example 2.1]{CN2026}. Consequently, a polynomial bound on $\delta_n(A)$ alone need not
imply a polynomial bound on $c_n(A)$. 

\begin{remark}
The inequality $\delta_n(B)\leq\delta_n(A)$ can fail even when
$B\in\Var(A)$. Indeed, $E_2\in\Var(\UT_2(F))$ and
\[
 \delta_n(E_2)=\binom{n}{2}>0=\delta_n(\UT_2(F)),\, n\geq 3.
\]
\end{remark}

This example raises the question of when a polynomial bound on the
proper central codimensions of a variety implies one on its ordinary
codimensions, and how the degrees of the two bounds compare.
Motivated by the work of Hristova and Castilho de Mello \cite{HCM2025}
and of Grishin and Pchelintsev \cite{GP2015} on Lie nilpotency
identities, we consider associative algebras $A$ whose associated
Lie algebra $A^{(-)}$ is nilpotent. Equivalently, $A$ satisfies the
identity $[x_1,\ldots,x_k]$ for some $k\geq2$.

Note that if
$[x_1,\ldots,x_{k}]$ is an identity, then
$[x_1,\ldots,x_{k-1}]$ is central. More generally, repeated commutation of any polynomial
with new variables eventually gives an identity. This allows the
kernels in \eqref{eq:comparison-kernel} to control the ordinary
codimensions.

\begin{theorem}\label{thm:proper-ordinary-Lie-comparison}
Let $A$ be an associative algebra over $F$ satisfying
$[x_1,\ldots,x_{k+1}]\in\Id(A)$ for some $k\geq1$. Then,
for every $n\geq1$,
\begin{equation*}\label{eq:proper-ordinary-Lie-comparison}
 \delta_n(A)\leq c_n(A)
 \leq\sum_{j=0}^{k-1}\delta_{n+j}(A).
\end{equation*}
\end{theorem}

\begin{proof}

By (\ref{eq:sum}), it is clear that
$\delta_n(A)\leq c_n(A)$.

In order to prove the upper bound for $c_n(A)$, fix $n\geq1$ and consider the maps $\mathcal{L}_m$ defined in \eqref{eq:comparison-map}. Set
\[
 H_0=P_n(A)\quad \mbox{ and }\quad 
 H_j=\mathcal{L}_{n+j-1}\cdots \mathcal{L}_n(P_n(A))\subseteq P_{n+j}(A),
\] for all $1\leq j\leq k$. The composition of $k$ maps sends the class of $f$ to the class of
\[
 [f,x_{n+1},\ldots,x_{n+k}].
\] 
This polynomial is an identity of $A$, since $[x_1, \ldots, x_{k+1}]\equiv 0$ on $A$. 
Therefore $H_k=\{0\}$.
Fix $0\leq j<k$. By definition, $H_{j+1}=\mathcal{L}_{n+j}(H_j)$,
so every element of $H_{j+1}$ is the image of some element of $H_j$.
Thus the restricted map $\left.\mathcal{L}_{n+j}\right|_{H_j}\colon H_j\rightarrow H_{j+1}$ is surjective. Its kernel consists of the elements of $H_j$ that
$\mathcal{L}_{n+j}$ sends to zero. Hence
\[
 \ker\bigl(\left.\mathcal{L}_{n+j}\right|_{H_j}\bigr)
 =\{h\in H_j\mid \mathcal{L}_{n+j}(h)=0\}
 =H_j\cap\ker\mathcal{L}_{n+j}.
\] rank--nullity theorem 
and \eqref{eq:comparison-kernel} give
\begin{align*}
 \dim_F H_j-\dim_F H_{j+1}
 =\dim_F(H_j\cap\ker \mathcal{L}_{n+j})\leq\dim_F\ker \mathcal{L}_{n+j}=\delta_{n+j}(A).
\end{align*} 
Summing over $j=0,\ldots,k-1$ and using $H_0=P_n(A)$ and $H_k=0$,
we obtain
\begin{align*}
 c_n(A)
 =\dim_F H_0-\dim_F H_k=\sum_{j=0}^{k-1}\bigl(\dim_F H_j-\dim_F H_{j+1}\bigr)
 \leq\sum_{j=0}^{k-1}\delta_{n+j}(A).
\end{align*}

\end{proof}

\begin{corollary}\label{cor:Lie-polynomial-comparison}
Let $A$ be an associative algebra over $F$ satisfying $[x_1,\ldots,x_{k+1}]\in\Id(A)$ for some $k\geq1$, and let $t\geq0$. Then
$\delta_n(A)=O(n^t)$ if and only if $c_n(A)=O(n^t).$ Moreover, $\delta_n(A)=\Theta(n^t)$ implies $c_n(A)=\Theta(n^t)$.
\end{corollary}

\begin{proof}
Choose a fixed $k$ such that $[x_1,\ldots,x_{k+1}]$ is an
identity of $A$. Suppose that $\delta_n(A)=O(n^t)$. Choose
$C_0>0$ and $n_0\geq1$ such that $\delta_m(A)\leq C_0m^t$ for $m\geq n_0$. Then, for $n\geq n_0$,
Theorem~\ref{thm:proper-ordinary-Lie-comparison} yields
\[
 c_n(A)\leq C_0\sum_{j=0}^{k-1}(n+j)^t
 \leq C_0k(n+k-1)^t
 \leq C_0k^{t+1}n^t,
\]
where the last step uses $n+k-1\leq k n$. The inequality
$\delta_n(A)\leq c_n(A)$ gives the reverse implication and also
transfers a lower bound of order $n^t$ from $\delta_n(A)$ to $c_n(A)$.
\end{proof}

Combining Corollary~\ref{cor:Lie-polynomial-comparison} with the
classification of Cota, Matos and Quintino \cite{CMQ} for ordinary codimensions
gives the following result.

\begin{corollary}\label{cor:Lie-quadratic-classification}
Let $A$ be an associative algebra over a field $F$ of characteristic
zero. Suppose that $[x_1,\ldots,x_{k+1}]\in\Id(A)$ for some $k\geq1$.
The following conditions are equivalent.
\begin{enumerate}
\item $\delta_n(A)=O(n^2)$.
\item $c_n(A)=O(n^2)$.
\item $A$ is PI-equivalent to one of $N$, $F\oplus N$ or $E_2\oplus N$,
where $N$ is a nilpotent $F$-algebra, possibly zero.
\end{enumerate}
In the three cases of \textup{(3)}, $\delta_n(A)$ is eventually equal
to $0$, $1$ or $\binom{n}{2}$, respectively.
\end{corollary}

\begin{proof}
Corollary~\ref{cor:Lie-polynomial-comparison} with $t=2$ gives
\textup{(1)}$\Rightarrow$\textup{(2)}. For
\textup{(2)}$\Rightarrow$\textup{(3)}, apply \cite[Corollary~5.5]{CMQ}.
In its third case, every matrix algebra other than $A_2:=F(e_{11}+e_{22}+e_{33})+Fe_{12}+Fe_{13}+Fe_{23}\subseteq UT_3$ contains
elements $u\neq0$ and $h$ with $[u,h]=u$, so it fails the assumed
commutator identity. Since $A_2$ is PI-equivalent to $E_2$, by
\cite[Lemma~4]{GLM}, this gives
\textup{(3)}. Finally, under \textup{(3)}, Remark~\ref{lem:basic}(2)
and Example~\ref{ex:central-comparison-sharp} give the stated eventual
values of $\delta_n(A)$ and hence \textup{(1)}.
\end{proof}

The same list also classifies the varieties with central codimensions bounded by a constant, as shown by
Cota, Ioppolo and Vieira~\cite{CIV}.

We finish this section with some examples. 

\begin{example}\label{ex:comparison-grassmann}
Let $E$ be the infinite-dimensional unitary Grassmann algebra over
a field $F$ of characteristic zero. The variety $\Var(E)$ has almost
polynomial growth for both the ordinary and the proper central
codimensions \cite{GLPM2024, LaMattina2007}. Every proper subvariety
$\mathcal W$ of $\Var(E)$ therefore has polynomially bounded ordinary
codimensions. Since $\mathcal W$ inherits the identity
$[x_1,x_2,x_3]\equiv0$ from $E$,
Corollary~\ref{cor:Lie-polynomial-comparison} gives the same optimal
degree for polynomial bounds on its ordinary and proper central codimensions.

La Mattina \cite{LaMattina2007} showed that each such $\mathcal W$ is generated by an algebra of one of the forms
\[
 N,\qquad F\oplus N,\qquad E_{2k}\oplus N,
\] for some $k\geq 1$, where $N\in\Var(E)$ is nilpotent and $E_{2k}$ is the unitary
Grassmann algebra on $2k$ generators. Moreover,  for $k\geq1$, the formulas for the ordinary and proper central codimensions, see \cite[Teorema 3.5]{GLP} \cite[Theorem 4.4(2)]{CCNV2025}, give
\[
 c_n(E_{2k})=\sum_{j=0}^{k}\binom{n}{2j}
 \quad \mbox{ and }\quad 
 \delta_n(E_{2k})=\binom{n}{2k}
       +\sum_{j=1}^{k-1}\binom{n-1}{2j-1}.
\]
 This result confirms Corollary \ref{cor:Lie-polynomial-comparison} within the
variety defined by $[x_1,x_2,x_3]\equiv 0$.
\end{example}

\begin{example}\label{ex:comparison-local-Lie}
Let $F$ be a field of characteristic zero. For $t\geq2$, let $J_t$
be the ideal of strictly upper triangular matrices in $\UT_t(F)$
and set $U_t=FI_t\vs J_t$, where $I_t$ is the identity matrix.
Since $U_t/J_t\cong F$, the ordinary codimensions of $U_t$ are
polynomially bounded \cite{GZ2001}. For $a_i=\lambda_i I_t+u_i$
with $u_i\in J_t$, we have
\[
 [a_1,\ldots,a_t]=[u_1,\ldots,u_t]\in J_t^t=\{0\}.
\]
Thus $U_t$ satisfies the hypothesis of
Corollary~\ref{cor:Lie-polynomial-comparison}, which gives the same polynomial degree on $c_n(U_t)$ and $\delta_n(U_t)$.
\end{example}

\section{When the proper central codimensions are bounded by a constant}
\label{sec:bounded-proper-central}

In this section we characterize the varieties whose proper central codimensions are bounded by a constant. We first reduce the study of PI-algebras to that of algebras that decompose, as vector spaces, into the direct sum of a unitary subalgebra and a nilpotent ideal.

\begin{lemma}
\label{lem:bpc-structural-reduction}
Let $\mathcal V$ be a variety generated by a PI-algebra. Then
$\mathcal V=\operatorname{var}(B)$ for an algebra
$B=R\dotplus I,$ where $I$ is a nilpotent ideal and $R$ is either zero or a nonzero unitary subalgebra. If $\mathcal V$ is not nilpotent then $R\neq \{0\}$.
\end{lemma}

\begin{proof}
Write $\mathcal V=\operatorname{var}(A)$. By Kemer's
representability theorem \cite[Theorem~1.3]{AKB2010}, there exist a field extension $L$ of $F$ and a finite-dimensional $L$-superalgebra $D$ such that
\[
\operatorname{Id}_F(A)=\operatorname{Id}_F(E_L(D)),
\]
where $E_L(D)$ denotes the Grassmann envelope of $D$. After extending scalars from \(L\) to its algebraic closure, by the graded Wedderburn--Malcev theorem \cite[Theorem 3.5.4]{GZbook}, we may write
$D=S\dotplus J(D),$ where $S$ is a graded semisimple subalgebra and $J(D)$ is a graded
nilpotent ideal. Set
\[
B=E_L(D),\qquad R=E_L(S),\qquad I=E_L(J(D)),
\]
and regard these envelopes as $F$-algebras. Then
$B=R\dotplus I$, and $I^s=\{0\}$ whenever $J(D)^s=\{0\}$. If $S\neq\{0\}$, its identity $1_S$ is even, so
$e=1\otimes1_S$ is an identity of $R$. If $S=\{0\}$, then $B=I$ is
nilpotent. Since $A\sim_T B$, the assertions follow.
\end{proof} 

\begin{remark}
\label{rem:bpc-cocharacters}
 If $\delta_n(A)$ is bounded by a constant, then, for all
sufficiently large $n$,
\begin{equation}
\chi_n^\delta(A)
=m_{(n)}^\delta\chi_{(n)}+m_{(1^n)}^\delta\chi_{(1^n)},
\qquad m_{(n)}^\delta,m_{(1^n)}^\delta\in\{0,1\}.
\label{eq:bpc-two-characters}
\end{equation}
Indeed, for sufficiently large $n$, every other irreducible
character of $S_n$ has degree at least $n-1$, see for instance \cite{Rasala}.
Such a constituent is therefore excluded by boundedness.
Moreover, since \(P_n\) is the regular \(S_n\)-module, the trivial and sign characters each occur with multiplicity one in its character. Hence each occurs with multiplicity at most one in \(\chi_n^\delta(A)\).
\end{remark} 

Let $A=R\dotplus I$, where $R$ is a unitary subalgebra and $I$ is
a nilpotent ideal, and let $e=1_R$. Since $e^2=e$, left and right
multiplication by $e$ define idempotent linear operators on $A$.
These operators commute by associativity, so their simultaneous
eigenspaces give the decomposition
\begin{equation} 
\label{decompositionofA}
A=A_{11}\dotplus A_{10}\dotplus A_{01}\dotplus A_{00},
\qquad
A_{ij}=\{a\in A:ea=ia,\ ae=ja\},
\quad i,j\in\{0,1\}.
\end{equation} This decomposition satisfies the multiplication rules
\[
 A_{ij}A_{j\ell}\subseteq A_{i\ell},
 \qquad
 A_{ij}A_{k\ell}=\{0\}\quad\text{if }j\ne k.
\]
Moreover, $A_{00}\subseteq I$. Indeed, write $a\in A_{00}$ as
$a=r+u$, with $r\in R$ and $u\in I$. Since $ea=0$ and $er=r$,
we have $r=-eu\in R\cap I=\{0\}$. Thus $a=u\in I$. 

\begin{lemma}
\label{lem:bpc-bounded-representative} Let $A=R\dotplus I$, where $R$ is a unitary subalgebra and $I$ is a nilpotent ideal. If $\delta_n(A)$ is bounded by a constant, then either $\delta_n(A)=0$ for all
sufficiently large $n$, or $A\sim_T F\oplus N$ for some nilpotent algebra $N$. In the latter case, $\delta_n(A)=1$ for all
sufficiently large $n$.
\end{lemma} 

\begin{proof}
Choose $s$ with $I^s=\{0\}$, and let $n_0\geq\max\{3,s\}$ be such that
\eqref{eq:bpc-two-characters} holds for $A$ whenever $n\geq n_0$.

Suppose that $m_{(1^n)}^\delta=1$ for some $n\geq n_0$. Since the sign
representation occurs only once in $P_n$, the standard polynomial
\[
St_n=\sum_{\sigma\in S_n}\operatorname{sgn}(\sigma)
x_{\sigma(1)}\cdots x_{\sigma(n)}
\]
is a proper central polynomial of $A$. Consequently,
\[
h=St_n(x_1x_2+x_2x_1,x_3,\ldots,x_{n+1})
\]
is central on $A$. It is symmetric in $x_1,x_2$ and alternating
in $x_3,x_4$, so its class in $\Delta_{n+1}(A)$ has neither a sign
nor a trivial component. By \eqref{eq:bpc-two-characters},
$h\in\operatorname{Id}(A)$. Substituting $x_1=e$ and $x_2=r\in R$
gives $2St_n(r,a_2,\ldots,a_n)=0$. By alternation, $St_n$ thus
vanishes whenever any argument lies in $R$. Evaluations entirely
in $I$ also vanish, since $n\geq s$. Hence $St_n$ is an identity,
a contradiction.

Thus $m_{(1^n)}^\delta=0$ for $n\geq n_0$. If also $m_{(n)}^\delta=0$ in every
such degree, the first alternative holds. Otherwise, the complete
symmetrization
\[
q_n=\sum_{\sigma\in S_n}x_{\sigma(1)}\cdots x_{\sigma(n)}
\]
is central on $A$ for some $n\geq n_0$. Since
$q_n(e,\ldots,e)=n!e$, we obtain $e\in Z(A)$ and therefore
\[
A=eAe\oplus A_{00}.
\]
For $a\in eAe$, the equality $q_n(a,e,\ldots,e)=n!a$ shows that
$eAe$ is commutative. It is nonzero and unitary, hence
$eAe\sim_T F$. Since $A_{00}\subseteq I$ is nilpotent, the second
alternative follows with $N=A_{00}$.
\end{proof}

It remains to consider the case where \(\delta_n(A)=0\) for all sufficiently large \(n\).

\begin{lemma}
\label{lem:bpc-eventually-zero} Let $A=R\dotplus I$, where $R$ is a unitary subalgebra with unity \(e=1_R\), and $I$ is a nilpotent ideal. Suppose that $\delta_n(A)=0$ for all sufficiently large $n$, and
let $K$ be the largest two-sided ideal of $A$ contained in
$A_{00}$. Then $B=A/K$ satisfies
$\operatorname{Id}^{z}(B)=\operatorname{Id}(B),$ and $A\sim_T B\oplus N$ for some nilpotent algebra $N$.
\end{lemma}

\begin{proof}
The ideal $K$ is the sum of all two-sided ideals contained in
$A_{00}$. Choose $s,d\geq2$ such that $I^s=\{0\}$ and $\delta_n(A)=0$ for $n\geq d$. Since
$K\subseteq A_{00}\subseteq I$ and $RK=KR=\{0\}$,
\[
[K,\underbrace{A,\ldots,A}_{r}]
\subseteq I^{r+1},
\] for all $r\geq0$. Indeed, every intermediate commutator remains in $K$, so each
further commutation with $A=R\dotplus I$ reduces to one with $I$.

We claim that, for all $n\geq d$,
\begin{equation}
P_n\cap\operatorname{Id}(B)
=P_n\cap\operatorname{Id}(A).
\label{eq:bpc-high-identities}
\end{equation} 

Since $B=A/K$ is a quotient of $A$, we have
$P_n\cap\operatorname{Id}(A)\subseteq P_n\cap\operatorname{Id}(B)$.
For the reverse inclusion, fix $n\geq d$ and suppose that
$f\in P_n\cap\operatorname{Id}(B)$ is not an identity of $A$.
Then every value of $f$ on $A$ lies in $K$. For $r\geq 0$, set
\[
g_r=[f,x_{n+1},\ldots,x_{n+r}],
\qquad g_0=f.
\]
By the inclusion above, every value of $g_r$ on $A$ lies in
$I^{r+1}$. Since $I^s=\{0\}$, it follows that
$g_r\in\operatorname{Id}(A)$ for every $r\geq s-1$.
On the other hand, $g_0=f\notin\operatorname{Id}(A)$.
Hence there exists a largest $r\geq 0$ such that
$g_r\notin\operatorname{Id}(A)$.

Set $g=g_r$. By maximality of $r$, we have
\[
[g,x_{n+r+1}]=g_{r+1}\in\operatorname{Id}(A).
\]
Thus every value of $g$ on $A$ commutes with every element of $A$.
Since $g$ has a nonzero value by construction, it is a proper
central polynomial of $A$. Moreover, $g$ is multilinear of degree
$n+r$, so its class in $\Delta_{n+r}(A)$ is nonzero. This gives
$\delta_{n+r}(A)\geq 1$, contrary to our hypothesis, since
$n+r\geq d$. This proves \eqref{eq:bpc-high-identities}.

Since $B\in\operatorname{var}(A)$,
\eqref{eq:bpc-high-identities} and
\cite[Proposition~4.12]{CN2026} give
$A\sim_T B\oplus N$ for some nilpotent algebra $N$. 

It remains to prove that $B$ has no proper central polynomials. Write $\bar e=e+K$ and consider the corresponding components
of $B=B_{00}+B_{10}+B_{01}+B_{11}$ as in (\ref{decompositionofA}).  Let $\pi:A\to B=A/K$ be the quotient map. We claim that $\pi^{-1}(B_{00})=A_{00}$. Indeed, if $\pi(c)\in B_{00}$,
then $$\pi(ec)=\bar e\pi(c)=0\quad \mbox{ and }\quad  \pi(ce)=\pi(c)\bar e=0.$$
Thus $ec,ce\in K$. Since $K\subseteq A_{00}$, we have
$e(ec)=0$ and $(ce)e=0$. By $e^2=e$, it follows that
$ec=ce=0$, so $c\in A_{00}$. Conversely, if $c\in A_{00}$,
then $ec=ce=0$, and hence $\pi(c)\in B_{00}$.

In particular, $Z(B)\cap B_{00}=\{0\}$. To see this, let
$z=c+K\in Z(B)\cap B_{00}$, and let $Q$ be the two-sided ideal
of $B$ generated by $z$. Since $z$ is central in $B$, we have
$Q=Fz+Bz$. For every $b\in B$,
\[
\bar e(bz)=\bar e(zb)=(\bar e z)b=0,
\qquad
(bz)\bar e=b(z\bar e)=0.
\]
Thus $Q\subseteq B_{00}$. It follows that $\pi^{-1}(Q)$ is a
two-sided ideal of $A$ satisfying
\[
K\subseteq \pi^{-1}(Q)\subseteq \pi^{-1}(B_{00})=A_{00}.
\]
By the choice of $K$, we obtain $\pi^{-1}(Q)=K$. Since $\pi(c)=z\in Q$, this gives $c\in K$ and hence $z=0$.

We first show that \(\delta_n(B)=0\) for \(n\geq d\). Let \(f\in P_n\cap\operatorname{Id}^z(B)\). Then \([f,x_{n+1}]\in\operatorname{Id}(B)\). By the equality of the ordinary multilinear identities in degree \(n+1\), we have \([f,x_{n+1}]\in\operatorname{Id}(A)\). Hence \(f\in\operatorname{Id}^z(A)\). Since \(\delta_n(A)=0\), it follows that \(f\in\operatorname{Id}(A)\subseteq\operatorname{Id}(B)\).

Let $f\in P_m\cap\operatorname{Id}^{z}(B)$ with $m<d$ and choose $t\geq2$
such that $m+t-1\geq d$. Replacing any variable of $f$ by a
product of $t$ new variables gives a multilinear central
polynomial of degree at least $d$, hence an identity of $B$.
Thus $f$ vanishes whenever any argument belongs to $B^t$,
the span of all products of $t$ elements of $B$.
Every component of $B$ other than $B_{00}$ is contained in
$B^t$, since
\[
b=\bar e^{\,t-1}b\quad\text{if }b\in B_{1j},
\qquad
b=b\bar e^{\,t-1}\quad\text{if }b\in B_{i1}.
\]
By multilinearity, only evaluations entirely in the subalgebra
$B_{00}$ remain. Their values belong to
$Z(B)\cap B_{00}=\{0\}$, so $f$ is an identity. Multilinearization
now gives $\operatorname{Id}^{z}(B)=\operatorname{Id}(B)$.
\end{proof}

We can now state the main result of this section. 

\begin{theorem}
\label{thm:bpc-classification}
Let $A$ be a PI-algebra over a field $F$ of characteristic zero. The following conditions are equivalent:
\begin{enumerate}
\item[(1)] There exists a constant $c$ such that $\delta_n(A)\leq c$
for every $n\geq1$.
\item[(2)] $A$ is $T$-equivalent to either $F\oplus N$ or 
$B\oplus N,$
where $N$ is nilpotent and
$\operatorname{Id}^{z}(B)=\operatorname{Id}(B)$.
\item[(3)] The sequence $\delta_n(A)$ is eventually equal to zero
or eventually equal to one.
\end{enumerate}
\end{theorem} 

\begin{proof}
Assume (1). By Lemma~\ref{lem:bpc-structural-reduction}, we may
replace $A$ by a $T$-equivalent algebra and write $A=R\dotplus I$,
where $I$ is a nilpotent ideal and $R$ is either zero or unitary.
If $R=\{0\}$, then $A=I$ is nilpotent, so (2) holds with
$B=\{0\}$ and $N=I$.

Suppose now that $R\neq\{0\}$. Since the sequence $\delta_n(A)$
is bounded by a constant, Lemma~\ref{lem:bpc-bounded-representative} gives two
possibilities. Either $A\sim_T F\oplus N$ for some nilpotent
algebra $N$, or $\delta_n(A)=0$ for all sufficiently large $n$.
In the first case, (2) holds directly. In the second case,
Lemma~\ref{lem:bpc-eventually-zero} gives $A\sim_T B\oplus N$
for some nilpotent algebra $N$ and some algebra $B$ satisfying
$\operatorname{Id}^{z}(B)=\operatorname{Id}(B)$. This proves (2).

To prove $(2)\Rightarrow(3)$, choose $s$ such that $N^s=\{0\}$.
By Remark~\ref{lem:basic}(2), the nilpotent summand does not affect
$\delta_n$ for $n\geq s$. Thus $\delta_n(A)=\delta_n(F)=1$ in
the first case, and $\delta_n(A)=\delta_n(B)=0$ in the second,
for every $n\geq s$. Finally, $(3)\Rightarrow(1)$ follows because
an eventually constant sequence is bounded by a constant.
\end{proof}

\section{At most linear proper central codimension growth}
\label{sec:linear-proper-central}

In this section we prove that an algebra whose proper central codimensions have at most linear growth already has bounded proper central codimensions. We begin with the
restriction that a linear bound imposes on the proper central cocharacters.

\begin{remark}\label{rem:lpc-four-characters}
If $\delta_n(A)=O(n)$, then, for all sufficiently large $n$, the only
irreducible characters that can occur in $\chi_n^\delta(A)$ are
\[
 \chi_{(n)},\qquad \chi_{(n-1,1)},\qquad
 \chi_{(1^n)},\qquad \chi_{(2,1^{n-2})}.
\]
Indeed, by Rasala's bounds \cite{Rasala}, every other irreducible
character has degree at least $n(n-3)/2$ for all sufficiently large
$n$. A single copy of such a character would give
$\delta_n(A)\geq n(n-3)/2$. The trivial and sign characters have
degree one and each has multiplicity at most one, as in
Remark~\ref{rem:bpc-cocharacters}.
\end{remark}

As in Section~\ref{sec:bounded-proper-central}, consider an algebra $A=R\vs I$, where $I^s=\{0\}$ and $R$ is a nonzero unitary subalgebra
with identity $e$. We use the components $A_{ij}$ from \eqref{decompositionofA}. In particular, $A_{11}$ is a unitary
subalgebra with identity $e$, $R\subseteq A_{11}$ and $A_{00}\subseteq I$. The next lemma rules out the last two characters
in Remark~\ref{rem:lpc-four-characters}.

\begin{lemma}\label{lem:lpc-near-row}
For $A=R\vs I$ as above, $\delta_n(A)=O(n)$ if and only if, for all
sufficiently large $n$,
\[
 \chi_n^\delta(A)=m_{(n)}^\delta\chi_{(n)}+m_{(n-1,1)}^\delta\chi_{(n-1,1)},
\]
where $m_{(n)}^\delta\in\{0,1\}$ and the nonnegative integers $m_{(n-1,1)}^\delta$
are bounded independently of $n$.
\end{lemma}

\begin{proof}
Assume $\delta_n(A)=O(n)$ and choose $n_0\geq\max\{s,5\}$ so that
Remark~\ref{rem:lpc-four-characters} applies in every degree
$n\geq n_0$. Suppose that $\chi_\lambda$ occurs for some $n\geq n_0$
and $\lambda\in\{(1^n),(2,1^{n-2})\}$. By Proposition \ref{prop:central-young-generator}, there is a central polynomial
$p\in P_n-\Id(A)$ alternating in the variables of the first
column of a tableau of shape $\lambda$. This column has at least
$n-1$ entries.

By multilinearity, we may choose $a_1,\ldots,a_n\in R\cup I$ such
that $p(a_1,\ldots,a_n)\neq0$. Since $I^s=\{0\}$ and $n\geq s$, some
$a_j$ belongs to $R$. Let $h$ be the polynomial obtained from $p$ by replacing
$x_j$ with
\[
 \sum_{\sigma\in S_3}u_{\sigma(1)}u_{\sigma(2)}u_{\sigma(3)}.
\]
 Then $h$ is a multilinear central polynomial of degree $n+2$.
Let $e=1_R$ and evaluate $h$ by setting $x_i\mapsto a_i$ for every $i\ne j$
and $(u_1,u_2,u_3)\mapsto (e,e,a_j)$. Since $e$ is the identity of $R$
and $a_j\in R$, each of the six products in the sum replacing $x_j$
has value $a_j$. By multilinearity of $p$, the resulting value of $h$
is $6p(a_1,\ldots,a_n)\ne0$.\black Thus the class
of $h$ in $\Delta_{n+2}(A)$ is nonzero. Moreover, $h$ is symmetric
in the three new variables and alternating in at least $n-2$ of the
original variables.

 Since $F$ has characteristic zero, decompose $\Delta_{n+2}(A)$ into
irreducible $FS_{n+2}$-modules. The nonzero class of $h$ has a nonzero
component $v$ in a summand of shape $\mu$. Permutations act on each
summand separately, so $v$ inherits the symmetry and alternation
properties of $h$. On $Fv$, permutations of $n-2$ chosen alternating variables act by
their sign, giving the representation $S^{(1^{n-2})}$. Permutations
of the three new variables fix $v$, so $Fv$ gives the trivial
representation $S^{(3)}$ for that subgroup. Applying the branching
rule \cite[Theorem~9.2(ii)]{James1978} repeatedly to these two
restrictions shows that the Young diagram of $\mu$ contains both
$(1^{n-2})$ and $(3)$.   Thus $\mu$ has at least $n-2\geq3$ rows and at least three columns, contrary to Remark~\ref{rem:lpc-four-characters}.

It follows that only $\chi_{(n)}$ and $\chi_{(n-1,1)}$ can occur
for all $n\geq n_0$. Denoting the multiplicity of $\chi_{(n-1,1)}$ by $m_{(n-1,1)}^\delta$ we obtain
\[
 \delta_n(A)=m_{(n)}^\delta+(n-1)m_{(n-1,1)}^\delta.
\]
The bound $\delta_n(A)=O(n)$ implies that $m_{(n-1,1)}^\delta$ is bounded independently of $n$. The same equality proves the converse.
\end{proof}

Suppose that $\chi_{(n-1,1)}$ occurs in $\chi_n^\delta(A)$.
Let $T$ be the tableau with first row $1,\ldots,n-1$ and with
$n$ below $1$. By Proposition~\ref{prop:central-young-generator},
we may choose $q\in P_n\cap\Idz(A)$ such that
$f=e_Tq\notin\Id(A)$. The polynomial $f$ is central on $A$ and
symmetric in $x_1,\ldots,x_{n-1}$. Since $b_T=1-(1\,n)$ and
permuting variables preserves the sum of the coefficients, we have
\[
 \aug(f)=(n-1)!\bigl(\aug(q)-\aug((1\,n)\cdot q)\bigr)=0.
\]

For an $F$-algebra $B$ and a polynomial $p$ in $m$ variables, write
\[
 \textnormal{Im}_B(p)=\Span_F\{p(b_1,\ldots,b_m)\mid b_1,\ldots,b_m\in B\}.
\]


The symmetry in $n-1$ variables allows us to recover the span of the values of $f$ on $A$ from its evaluations on $A_{11}$.

\begin{lemma}\label{lem:lpc-corner-values}
Let $A=R\vs I$ be as above, with $I^s=\{0\}$, and let
$n\geq\max\{s,2\}$. If $f\in P_n\cap\Idz(A)$ is symmetric in $n-1$ of its variables, then
\begin{equation*}\label{eq:lpc-value-spaces}
 \textnormal{Im}_A(f)=\textnormal{Im}_{A_{11}}(f).
\end{equation*}
In particular, if $f$ has a nonzero value on $A$, then it has a nonzero evaluation with all arguments in $A_{11}$.
\end{lemma}

\begin{proof}
Relabel the variables so that $f$ is symmetric in its first $n-1$
variables. Suppose first that $a_1,\ldots,a_{n-1}$ commute with $e$,
and let $a_n\in A$. By \eqref{decompositionofA}, we have
$a_j=(a_j)_{11}+(a_j)_{00}$ for every $j<n$.

Put $z=f(a_1,\ldots,a_n)$ and expand each monomial using the
decomposition of (\ref{decompositionofA}). Since $a_1,\ldots,a_{n-1}$ commute with $e$, only $a_n$ can have a nonzero component in $A_{10}$ or $A_{01}$. By the multiplication rules, every term involving $(a_n)_{10}$ belongs
to $A_{10}$, and every term involving $(a_n)_{01}$ belongs to
$A_{01}$. Hence these terms contribute neither to $z_{11}$ nor
to $z_{00}$. Moreover,
$A_{11}A_{00}=A_{00}A_{11}=\{0\}$. Hence
\[
 z_{ii}=f\bigl((a_1)_{ii},\ldots,(a_n)_{ii}\bigr),
\] for all $i\in \{0,1\}$. By the preceding argument, only products whose factors all lie in
$A_{00}$ can contribute to $z_{00}$. Since $A_{00}\subseteq I$ and
$I^s=\{0\}$, every such product vanishes when $n\geq s$. Hence
$z_{00}=0$. Also, $z$ is central, so it commutes with $e$ and
therefore belongs to $A_{11}\dotplus A_{00}$. It follows that
\begin{equation}\label{eq:lpc-commuting-values}
 f(a_1,\ldots,a_n)
 =f\bigl((a_1)_{11},\ldots,(a_n)_{11}\bigr)
 \in\textnormal{Im}_{A_{11}}(f).
\end{equation} 

 We now let the arguments of $f$ range over all of $A$. Suppose that
$f$ takes a value outside $\textnormal{Im}_{A_{11}}(f)$.  Choose such an evaluation $f(a_1,\ldots,a_n)$ with
the largest possible number $k$ of variables evaluated at $e$ among the first $n-1$. For each $j<n$ with $a_j\neq e$, decompose $a_j$ into
its components as in \eqref{decompositionofA}. Keep $a_n$ and the $k$ entries equal to $e$ fixed. By
multilinearity, some term of the expansion has value outside $\textnormal{Im}_{A_{11}}(f)$.
By maximality, it still has exactly $k$ copies of $e$ in the first
$n-1$ positions. Replacing the original tuple by this one, we may assume that each of $a_1,\ldots,a_{n-1}$ lies in one of the components $A_{11}, A_{10}, A_{01}, A_{00}$. 

By \eqref{eq:lpc-commuting-values}, if each of
$a_1,\ldots,a_{n-1}$ commutes with $e$, then $f(a_1,\ldots,a_n)$ belong to
$\textnormal{Im}_{A_{11}}(f)$, contrary to its choice. Thus at least
one of these elements does not commute with $e$. Such an element
belongs to $A_{10}$ or $A_{01}$. By symmetry of $f$ in
$x_1,\ldots,x_{n-1}$, we may place this element first and the $k$
copies of $e$ immediately after it. In this order, the chosen value is
\[
 v=f\bigl(a_1,\underbrace{e,\ldots,e}_{k},a_{k+2},\ldots,a_n\bigr),
 \qquad a_1\in A_{10}\cup A_{01}.
\]

If $a_1\in A_{10}$, then $[e,a_1]=a_1$, so we take $h=a_1$.
If $a_1\in A_{01}$, then $[e,a_1]=-a_1$, so we take $h=-a_1$.
In both cases $[e,h]=a_1$. Replace $a_1$ by $e$ in the evaluation
defining $v$. Since $f$ is central on $A$, the resulting value
commutes with $h$. Applying the rule $[xy,h]=[x,h]y+x[y,h]$ to
each monomial of $f$, we obtain
\[
\begin{aligned}
 0
 &= \bigl[f\bigl({e,\ldots,e},
                 a_{k+2},\ldots,a_n\bigr),h\bigr] = \sum_{\ell=1}^{k+1}
    f\bigl(\underbrace{e,\ldots,e}_{\ell-1},[e,h],
           \underbrace{e,\ldots,e}_{k+1-\ell},
           a_{k+2},\ldots,a_n\bigr) \\
 &\quad + \sum_{\ell=k+2}^{n}
    f\bigl(\underbrace{e,\ldots,e}_{k+1},
           a_{k+2},\ldots,a_{\ell-1},[a_\ell,h],
           a_{\ell+1},\ldots,a_n\bigr).
\end{aligned}
\]

In the $\ell$-th term of the first sum, the entry in position $\ell$
is $[e,h]=a_1$, and the other $k$ entries among the first $k+1$
are equal to $e$. Since $k+1\leq n-1$ and $f$ is symmetric in
$x_1,\ldots,x_{n-1}$, we may move $a_1$ to the first position.
Each term therefore equals $v$ so the first sum is $(k+1)v$.

Let $g$ denote the second sum. Each summand is a value of $f$
obtained by evaluating $x_1,\ldots,x_{k+1}$ at $e$. Since
$k+1\leq n-1$, any such value outside $\textnormal{Im}_{A_{11}}(f)$
would contradict the maximality of $k$. Thus each summand belongs
to $\textnormal{Im}_{A_{11}}(f)$, and so does $g$, since $\textnormal{Im}_{A_{11}}(f)$ is an $F$-subspace.

The first sum equals $(k+1)v$, so the previous identity gives $(k+1)v+g=0$. Since $F$ has characteristic zero, it follows that
\[
 v=-\frac{1}{k+1}\,g\in\textnormal{Im}_{A_{11}}(f),
\]
contrary to the choice of $v$.

\end{proof}

By Lemma~\ref{lem:lpc-corner-values}, it suffices to evaluate the
generator of the irreducible $S_n$-module associated with $(n-1,1)$ on the unitary subalgebra $A_{11}$. A nonzero evaluation there yields a lower bound for the proper central codimensions of the algebra $A$ after some arguments are specialized to $e$.

\begin{lemma}\label{lem:lpc-padding}
Let $e$ be a nonzero idempotent of $A$ and let $A_{11}$ be as in
\eqref{decompositionofA}.
Let $r\geq1$, $q\geq0$, and $p\in P_{r+q}\cap\Idz(A)$. In the
free associative algebra with identity, set
\[
 g(x_1,\ldots,x_r)
 =p(x_1,\ldots,x_r,\underbrace{1,\ldots,1}_{q}).
\]
Suppose that $g\notin\Id(A_{11})$ and that
$g(a_1,\ldots,a_r)=0$ whenever $a_1,\ldots,a_r\in A_{11}$
and $a_i=e$ for some $i$. Then
\[
 \delta_{m+q}(A)\geq\binom{m-1}{r-1}
 \qquad\text{for every }m\geq r.
\]
\end{lemma}

\begin{proof}
For each $S=\{i_1<\cdots<i_{r-1}\}\subseteq\{1,\ldots,m-1\}$,
put
\[
 p_S=p\left(x_{i_1},\ldots,x_{i_{r-1}},
       \prod_{j\in\{1,\ldots,m\}- S}x_j,\,
       z_1,\ldots,z_q\right),
\]
where the product is taken in increasing order. The product is nonempty, since it contains
$x_m$, and each $p_S$ is a multilinear central polynomial of $A$.

We show that the classes of the $p_S$ in $\Delta_{m+q}(A)$ are
linearly independent. Suppose that
\[
 \sum_{\substack{S\subseteq\{1,\ldots,m-1\}\\|S|=r-1}}
 \lambda_S p_S\in\Id(A),\qquad \lambda_S\in F.
\]
Choose $a_1,\ldots,a_r\in A_{11}$ such that
$g(a_1,\ldots,a_r)\neq0$. Fix a subset
$S_0=\{i_1<\cdots<i_{r-1}\}\subseteq\{1,\ldots,m-1\}$ and evaluate
\[
 \begin{aligned}
 x_{i_j}\mapsto a_j,\quad x_m\mapsto a_r,\quad 
 x_k\mapsto e \quad \mbox{ and }\quad 
 z_\ell \mapsto e.
 \end{aligned}
\] for all  $1\leq j\leq r-1$, $k\in\{1,\ldots,m-1\}-S_0$ and $1\leq\ell\leq q$. 
Every factor of $\prod_{j\notin S_0} x_j$ except $x_m$ is evaluated
at $e$, so the product takes the same value as $x_m$, namely $a_r$. Hence $p_{S_0}$ has value $g(a_1,\ldots,a_r)\neq0$.
For any other subset $S$, the set $S-S_0$ is nonempty.
An index in $S-S_0$ gives an individual argument of $p_S$
evaluated at $e$.  By the hypothesis on $g$, the value of $p_S$ is therefore zero. The assumed identity consequently gives
\[
 \lambda_{S_0}g(a_1,\ldots,a_r)=0.
\]
Since $g(a_1,\ldots,a_r)\neq0$, we obtain $\lambda_{S_0}=0$.
The subset $S_0$ was arbitrary, so every coefficient is zero,
proving linear independence. There are $\binom{m-1}{r-1}$ such
subsets, and therefore \[ \delta_{m+q}(A)\geq\binom{m-1}{r-1}.\] \end{proof}

Finally, we can present a characterization of varieties with at most linear proper central codimension growth. 

\begin{theorem}\label{thm:lpc-classification}
Let $A$ be a PI-algebra over a field $F$ of characteristic zero. Then, $\delta_n(A)=O(n)$ if and only if the sequence $\{\delta_n(A)\}_{n\geq1}$ is bounded by a constant.
\end{theorem}

\begin{proof}
If $\delta_n(A), n\geq1$, is bounded by a constant, then $\delta_n(A)=O(n)$.

Assume now that $\delta_n(A)=O(n)$.  By
Lemma~\ref{lem:bpc-structural-reduction} we may replace $A$ by a
PI-equivalent algebra of the form $A=R\vs I$, with $I^s=\{0\}$. If $R=\{0\}$, then $\delta_n(A)=0$ for all $n\geq s$ and so the result follows. Assume $R\neq \{0\}$ and let $e=1_R$. By Lemma~\ref{lem:lpc-near-row}, only $\chi_{(d)}$ and
$\chi_{(d-1,1)}$ can occur in $\chi_d^\delta(A)$ for sufficiently large $d$. Since the trivial character has multiplicity at most one, it suffices to exclude $\chi_{(d-1,1)}$ in those degrees. We show that its occurrence in any such degree forces a quadratic lower bound on the proper central codimensions.

Fix $d\geq\max\{s,2\}$ large enough for Lemma~\ref{lem:lpc-near-row}
to apply. Suppose, for a contradiction, that $\chi_{(d-1,1)}$ occurs
in $\chi_d^\delta(A)$. Choose $f\in P_d\cap\Idz(A)$ as above, with $f\notin\Id(A)$,
symmetric in $x_1,\ldots,x_{d-1}$ and with $\aug(f)=0$. By Lemma~\ref{lem:lpc-corner-values}, $f$ has a nonzero evaluation on $A_{11}$. To apply Lemma~\ref{lem:lpc-padding}, we need a specialization that retains a nonzero value on $A_{11}$ and vanishes whenever any of its remaining arguments is set equal to $e$.
We obtain this by choosing a nonzero evaluation $f(a_1,\ldots,a_d)$ on $A_{11}$ with the smallest possible number $r$ of arguments different from $e$. After relabeling the variables of $f$, we may
assume that these arguments are $a_1,\ldots,a_r$.

In the free algebra with identity, set
\[
 g(x_1,\ldots,x_r)
 =f(x_1,\ldots,x_r,\underbrace{1,\ldots,1}_{d-r}).
\]
Since $e$ is the identity of $A_{11}$, we have
$g(a_1,\ldots,a_r)=f(a_1,\ldots,a_d)\neq0$. If $g$ had a nonzero
value on $A_{11}$ with one of its arguments equal to $e$, this would
give a nonzero evaluation of $f$ with at most $r-1$ arguments different from $e$, contrary to the minimality of $r$.

For any $a\in A_{11}$, evaluating one variable of $f$ at $a$ and all the others at $e$ gives $\aug(f)\,a=0$, since each monomial has value $a$. Thus every nonzero evaluation of $f$ on $A_{11}$ has at least two arguments different from $e$, so $r\geq2$. Applying Lemma~\ref{lem:lpc-padding} with $p=f$ and $q=d-r$, we obtain
\[
 \delta_{m+d-r}(A)\geq\binom{m-1}{r-1},
\] for all $m\geq r$. 
Since $d-r$ is fixed, the hypothesis $\delta_n(A)=O(n)$ gives $\delta_{m+d-r}(A)=O(m)$. The lower bound $\binom{m-1}{r-1}$ is a polynomial in $m$ of degree $r-1$, so $r-1\leq1$. Since $r\geq2$, we conclude that $r=2$.  
With $r=2$, the specialization $g(x,y)$ is a linear combination
of $xy$ and $yx$. Since $g(1,1)=f(1,\ldots,1)=\aug(f)\,1=0$,
the two coefficients sum to zero, so $g(x,y)=c[x,y]$ for some
$c\in F$. Thus setting the last $d-2$ arguments of $f$ equal to
$e$ gives a scalar multiple of the commutator of the two remaining
arguments on $A_{11}$.

Now let $a,b\in A_{11}$. Since $e$ is the identity of $A_{11}$,
evaluating the specialization at $(a,b)$ gives
\begin{equation}\label{eq:lpc-commutator-value}
 f(a,b,\underbrace{e,\ldots,e}_{d-2})=g(a,b)=c[a,b].
\end{equation}
Since $g$ has a nonzero value on $A_{11}$, we have $c\neq0$. In particular, $[A_{11},A_{11}]\neq0$. Since $f$ is central on $A$,
\begin{equation}\label{eq:lpc-central-commutators}
 [A_{11},A_{11}]\subseteq Z(A).
\end{equation}

With $r=2$, Lemma~\ref{lem:lpc-padding} gives the linear lower
bound $m-1$. To obtain a quadratic lower bound, we will put any
pair of variables into the first two arguments of $f$ and multiply
by the remaining variables. This multiplication preserves
centrality if every value $z$ of $f$ annihilates all commutators
of $A$, since $[zw,b]=z[w,b]$ for $z\in Z(A)$.

We first work in $A_{11}$. We will use $\aug(f)=0$ to show that the values of $f$ lie in the ideal generated by the commutators. For this ideal to annihilate the commutators of $A_{11}$, it suffices
to prove that $[A_{11},A_{11}]^2=\{0\}$. To test a product of two commutators, we use two copies of $f$, each of which specializes to a scalar multiple of a commutator by \eqref{eq:lpc-commutator-value}. Let $\mathbf z$ and $\mathbf w$
be disjoint lists of $d-2$ new variables each, and set
\[
 p(x_1,x_2,x_3,x_4,\mathbf z,\mathbf w)
 =f(x_1,x_2,\mathbf z)f(x_3,x_4,\mathbf w).
\]
Since both factors take central values on $A$, we have
$p\in P_{2d}\cap\Idz(A)$. In the free algebra with identity,
setting the last $2d-4$ variables of $p$ equal to $1$ gives
\[
 h(x_1,x_2,x_3,x_4)
 \coloneqq g(x_1,x_2)g(x_3,x_4)
 =c^2[x_1,x_2][x_3,x_4].
\]
Since $e$ is the identity of $A_{11}$, for all
$a_1,\ldots,a_4\in A_{11}$ we have
\[
 h(a_1,a_2,a_3,a_4)
 =p(a_1,a_2,a_3,a_4,\underbrace{e,\ldots,e}_{2d-4})
 \in A_{11}\cap Z(A).
\]
If any $a_i$ equals $e$, one of the two commutators vanishes, so
$h(a_1,a_2,a_3,a_4)=0$.

Suppose that $h\notin\Id(A_{11})$. Then this specialization of $p$
has a nonzero value on $A_{11}$ and vanishes whenever one of its
four arguments equals $e$. Applying Lemma~\ref{lem:lpc-padding}
to $p$ with $r=4$ and $q=2d-4$, we obtain, for all $m\geq 4$,
\[
 \delta_{m+2d-4}(A)\geq\binom{m-1}{3}.
\] 
This cubic lower bound contradicts $\delta_{m+2d-4}(A)=O(m)$,
since $d$ is fixed. Hence $h\in\Id(A_{11})$. As $c\neq0$, every
product of two commutators in $A_{11}$ is zero, and therefore
$[A_{11},A_{11}]^2=\{0\}$. 

To show that the values of $f$ annihilate $[A_{11},A_{11}]$,
it suffices to show that they lie in the ideal generated by
these commutators, since $[A_{11},A_{11}]^2=\{0\}$. As $A_{11}$
has identity $e$ and its commutators are central, this ideal is
$M=A_{11}[A_{11},A_{11}]$.

In the commutative quotient $A_{11}/M$, all monomials of $f$
have the same value on a given tuple. Since $\aug(f)=0$, the
polynomial $f$ vanishes on this quotient, so its values on
$A_{11}$ lie in $M$. Combining this with
Lemma~\ref{lem:lpc-corner-values}, we obtain
\begin{equation}\label{eq:lpc-values-in-ideal}
 \textnormal{Im}_A(f)=\textnormal{Im}_{A_{11}}(f)\subseteq M,
 \qquad M[A_{11},A_{11}]=0.
\end{equation}

To extend this annihilation property to commutators of $A$, we show that multiplication by a value of $f$ depends only on the $A_{11}$ component of the other factor. Let $z\in\textnormal{Im}_A(f)$. Then $z\in Z(A)\cap A_{11}$, so
$ez=ze=z$. For $a\in A$, write $a_{11}=eae$. Centrality of $z$ gives
\[
 za_{11}=zeae=zae=aze=az=za.
\]
It follows that, for all $a,b\in A$,
\[
 zab=(za_{11})b=a_{11}zb=a_{11}zb_{11}=za_{11}b_{11}.
\]
Interchanging $a$ and $b$ and using \eqref{eq:lpc-values-in-ideal},
we obtain
\begin{equation}\label{eq:lpc-annihilation}
 z[a,b]=z[a_{11},b_{11}]=0.
\end{equation} for all $a,b\in A$.

Fix $m\geq3$. We will construct $\binom{m}{2}$ linearly independent classes in $\Delta_{m+d-2}(A)$, one for each pair of variables among $x_1,\ldots,x_m$. The variables in the pair occupy the two arguments of $f$ that produce the commutator in \eqref{eq:lpc-commutator-value}. We multiply by the remaining $x$-variables, which preserves centrality by \eqref{eq:lpc-annihilation}. For $1\leq i<j\leq m$, set
\[
 Q_{ij}=f(x_i,x_j,z_1,\ldots,z_{d-2})
        \prod_{k\in\{1,\ldots,m\}-\{i,j\}}x_k,
\]
where the factors in the product are taken in increasing order of $k$.
Each $Q_{ij}$ is multilinear of degree $m+d-2$. Under any evaluation
in $A$, its value is $vw$, where $v$ is a value of $f$ and $w$ is
the product of the remaining $m-2$ factors. For every $b\in A$,
\[
 [vw,b]=v[w,b]=0
\]
by the centrality of $v$ and \eqref{eq:lpc-annihilation}.
Hence $Q_{ij}\in P_{m+d-2}\cap\Idz(A)$.

To prove that the classes of the $Q_{ij}$ in $\Delta_{m+d-2}(A)$
are linearly independent, suppose that
\[
 \sum_{1\leq i<j\leq m}\lambda_{ij}Q_{ij}\in\Id(A),
 \qquad \lambda_{ij}\in F.
\]
Fix a pair $i_0<j_0$. We isolate its coefficient by giving only $x_{i_0}$ and $x_{j_0}$ values that can produce a nonzero commutator in \eqref{eq:lpc-commutator-value}. Choose $a,b\in A_{11}$ with $[a,b]\neq0$, evaluate $x_{i_0}$ at $a$ and $x_{j_0}$ at $b$, and evaluate all other variables at $e$.
By \eqref{eq:lpc-commutator-value}, the factor $f$ in $Q_{i_0j_0}$
has value $c[a,b]\in A_{11}$. The product following $f$ has value
$e=1_{A_{11}}$, so $Q_{i_0j_0}$ has value $c[a,b]\neq0$.
For every other pair $(i,j)$, at least one of $x_i,x_j$ is evaluated
at $e$, and \eqref{eq:lpc-commutator-value} gives zero for the
factor $f$. The relation therefore gives $\lambda_{i_0j_0}c[a,b]=0$,
so $\lambda_{i_0j_0}=0$. Since the pair was arbitrary, all coefficients
vanish. We have thus proved that
\[
 \delta_{m+d-2}(A)\geq\binom{m}{2},
\] for all $m\geq 3$. With \(d\) fixed, this contradicts \(\delta_n(A)=O(n)\).

It follows that $\chi_{(n-1,1)}$ has multiplicity zero for all
sufficiently large $n$. By Lemma~\ref{lem:lpc-near-row}, the only
constituent that can occur in these degrees is the trivial character,
with multiplicity at most one. Hence $\delta_n(A)\leq1$ for all
sufficiently large $n$. Since each $\delta_n(A)$ is finite, the result follows.
\end{proof}

Combining Theorems \ref{thm:bpc-classification} and \ref{thm:lpc-classification} gives the following corollary. 

\begin{corollary}
    Let $A$ be a PI-algebra over a field $F$ of characteristic zero.
Then, $\delta_n(A)=O(n)$ if and only if $A$ is PI-equivalent to $F\oplus N$ or $B\oplus N,$ where $N$ is a nilpotent algebra and $B$ is a PI-algebra satisfying $\Idz(B)=\Id(B)$. Consequently, there is no PI-algebra satisfying $\delta_n(A)=\Theta(n)$.
\end{corollary}

\section{At most quadratic proper central codimension growth}
\label{sec:quadratic-proper-central}

In this section, we classify, up to PI-equivalence, the unitary PI-algebras whose
proper central codimensions have at most quadratic growth. We start with the following technical lemma. 

\begin{lemma}\label{lem:quadratic-degree-three}
Let $A$ be a noncommutative unitary $F$-algebra. Suppose that
$p\in P_3\cap\Idz(A)$ is not an identity of $A$ and vanishes
whenever one of its arguments is $1_A$. Then
\[
 [x_1,x_2,x_3]\notin\Id(A)\quad \mbox{ and }\quad 
 [x_1,x_2,x_3,x_4]\in\Id(A).
\]
\end{lemma}

\begin{proof}
Let \(L_3\) be the span of the permutations of \([x,y,z]\). By the Poincaré-Birkhoff-Witt theorem, with \(x<y<z\), every \(p\in P_3\) can be written uniquely as
\[
p=\alpha xyz+\beta x[y,z]+\gamma y[x,z]+\delta z[x,y]+q,
\qquad q\in L_3.
\]

Evaluating at \((1_A,1_A,1_A)\) gives \(\alpha=0\). Choose \(r,s\in A\) with \([r,s]\ne0\). Since \(p\) vanishes at \((1_A,r,s)\), \((r,1_A,s)\), and \((r,s,1_A)\), we obtain \(\beta=\gamma=\delta=0\). Thus \(p\in L_3\).

In characteristic zero, $L_3$ is an irreducible $S_3$-module
\cite[Exercise~12.3.2]{Drensky}. Since \(p\) is central on \(A\) and its permutations span \(L_3\), we have \(L_3\subseteq P_3\cap\operatorname{Id}^z(A)\). Moreover, \(L_3\cap\operatorname{Id}(A)\) is a proper submodule because \(p\notin\operatorname{Id}(A)\), so it is zero. The preceding evaluations at \(1_A\) show that \(P_3\cap\operatorname{Id}(A)\subseteq L_3\), whence \(P_3\cap\operatorname{Id}(A)=\{0\}\). In particular, \([x_1,x_2,x_3]\) is central on \(A\) and has a nonzero evaluation. Its centrality gives \([x_1,x_2,x_3,x_4]\in\operatorname{Id}(A)\).
\end{proof}

Recall that $E_2$ denotes the unitary
Grassmann algebra on two generators, defined in
Example~\ref{ex:central-comparison-sharp}.

\begin{theorem}\label{thm:unitary-quadratic-classification}
Let $A$ be a nonzero unitary PI-algebra over a field $F$ of characteristic
zero. The following conditions are equivalent:
\begin{enumerate}
\item $\delta_n(A)=O(n^2)$.
\item[(2)] Either $\operatorname{Id}^{z}(A)=\operatorname{Id}(A)$ or $A$ is $T$-equivalent to $F$ or $E_2$.

\end{enumerate}
In the three cases of \textup{(2)}, $\delta_n(A)$ is eventually equal
to $0$, $1$ or $\binom{n}{2}$, respectively.
\end{theorem}

\begin{proof}   
Assume \textup{(1)}. If \(A\) is commutative, then \(A\sim_T F\) because \(A\) is nonzero and unitary. If \(A\) has no proper central polynomials, then \(\operatorname{Id}^z(A)=\operatorname{Id}(A)\). We may now assume that $A$ is noncommutative and admits a proper central polynomial. By multilinearization, choose a multilinear proper
central polynomial $f$ of least degree $m$.
We have $m\geq2$, since a nonzero scalar multiple of $x_1$ can be
central only on a commutative algebra. Setting any variable of $f$
equal to $1_A$ gives a multilinear central polynomial of degree
$m-1$, possibly zero. If this polynomial were not an identity, it
would contradict the minimality of $m$. Hence each such specialization
is an identity. 
Applying Lemma~\ref{lem:lpc-padding} with \(e=1_A\), \(r=m\), and \(q=0\), we obtain
\begin{equation*}\label{eq:quadratic-minimal-padding}
 \delta_n(A)\geq\binom{n-1}{m-1}.
\end{equation*} for all $n\geq m$. If $m\geq4$, this contradicts $\delta_n(A)=O(n^2)$. Thus $m=2$ or $3$.

Suppose $m=3$. By Lemma~\ref{lem:quadratic-degree-three},
$[x_1,x_2,x_3,x_4]\in\Id(A)$. If $m=2$, write
$f(x,y)=\lambda xy+\mu yx$ with $\lambda,\mu\in F$.
Since $f(x,1_A)=(\lambda+\mu)x$ is an identity of $A$,
we have $\lambda+\mu=0$. Thus $f(x,y)=\lambda[x,y]$ with
$\lambda\neq0$. The centrality of $f$ gives
$[x_1,x_2,x_3]\in\Id(A)$.

In either case, Corollary~\ref{cor:Lie-quadratic-classification} applies. Since $A$ is nonzero and unitary, it cannot be PI-equivalent to a nilpotent algebra. Hence $A$ is PI-equivalent to $F\oplus N$
or $E_2\oplus N$, where $N$ is nilpotent. By \cite[Remark~2.2]{CIV}, we may omit the nilpotent summand. Since $A$ is noncommutative,
we conclude that $A\Teq E_2$.

Conversely, assume \textup{(2)}. If $\Idz(A)=\Id(A)$, then
$\delta_n(A)=0$ for all $n\geq1$. If $A\Teq F$, then
$\delta_n(A)=\delta_n(F)=1$ for all $n\geq1$. Finally, if
$A\Teq E_2$, then Example~\ref{ex:central-comparison-sharp}\textup{(1)}
gives $\delta_n(A)=\delta_n(E_2)=\binom{n}{2}$ for all $n\geq3$.
Thus $\delta_n(A)=O(n^2)$ in each case.
\end{proof}

\section{Polynomial growth of higher degree and stable multiplicities}
\label{sec:polynomial-proper-central}

For an algebra of PI-exponent one, Gordienko
\cite[Theorem~3]{Gordienko2008} proved that, for each fixed
$\mu\vdash r$, the multiplicity of $\chi_{(n-r,\mu)}$ in the
ordinary cocharacter is eventually constant as $n$ increases. We prove the corresponding stabilization result for central and proper central
cocharacters and relate the number of boxes below the first row to the degree of a polynomial bound on $\delta_n(A)$.

As a consequence, if $\delta_n(A)=O(n^k)$ for some integer $k\geq0$,
then there exists a polynomial $Q_A\in\mathbb{Q}[X]$ of degree at
most $k$ such that $\delta_n(A)=Q_A(n)$ for all sufficiently large
$n$. In particular, when $\exp^\delta(A)=1$, we obtain the asymptotic
form proposed by Regev~\cite{Regev2016} for proper central codimensions,
\[
 \delta_n(A)\sim C_1n^{t_1},
 \qquad C_1\in\mathbb{Q}_{>0},\quad t_1\in\mathbb{Z}_{\geq0}.
\]

For central codimensions, the bound $c_n^z(A)=O(n^\ell)$ for some
integer $\ell\geq0$ likewise implies that $c_n^z(A)=Q_A^z(n)$ for
all sufficiently large $n$, where $Q_A^z\in\mathbb{Q}[X]$ has degree
at most $\ell$. In particular, when $\exp^z(A)=1$, we have
\[
 c_n^z(A)\sim C_2n^{t_2},
 \qquad C_2\in\mathbb{Q}_{>0},\quad t_2\in\mathbb{Z}_{\geq0}.
\]

We begin with a lemma showing how to detect nonzero proper central classes in sufficiently large degrees by evaluating their representatives on finite-dimensional subalgebras of a Grassmann envelope. We then use this lemma to characterize varieties with polynomially bounded proper central codimensions in terms of their proper central cocharacters.

\begin{lemma}\label{lem:polynomial-cocharacters-finite-evaluations}
Let $F$ be an algebraically closed field of characteristic zero, and
let $A=E(D)$ be the Grassmann envelope of a finite-dimensional
$F$-superalgebra $D$. Write
\[
 D=(D_1\oplus\cdots\oplus D_h)\dotplus J,\qquad J^s=\{0\},\quad s\geq2,
\]
where $J=J(D)$ and the $D_i$ are the graded-simple components.
Suppose that $\delta_m(A)$ is polynomially bounded. Then there is
a finite family of subalgebras
\[
 W_i=F(1\otimes e_i)\vs N,
\]
indexed by the one-dimensional components $D_i=Fe_i$, such that
each $W_i$ is finite-dimensional and $N$ is an ideal of each $W_i$
with $N^s=\{0\}$. For every $n\geq s$, every nonzero class in
$\Delta_n(A)$ has a nonzero evaluation on some $W_i$.
\end{lemma}

\begin{proof}
Fix $n\geq s$ and let $f\in P_n$ be a central polynomial which is
not an identity of $A$. By multilinearity, we may choose a nonzero
elementary evaluation
\[
 f(g_1\otimes d_1,\ldots,g_n\otimes d_n)
   =(g_1\cdots g_n)\otimes v\neq 0,
\]
where each $g_j$ is a Grassmann basis monomial and $d_j$ is a
homogeneous element of the same parity belonging to $J$ or to one
of the $D_i$. Here $v\in D$ is obtained by putting the Grassmann
factors of each word of $f$ in the order $g_1,\ldots,g_n$.

 Since $J$ is an ideal with $J^s=\{0\}$, at most $s-1$ of the $d_j$
lie in $J$. As $n\geq s$, some $d_j$ belongs to a semisimple summand
$D_i$. Let $C$ be the direct sum of the distinct components $D_i$ for which
the chosen nonzero evaluation of $f$ uses an argument in $E(D_i)$.
Since $f$ is central on $E(D)$, $C$ is \emph{centrally admissible}
in the terminology of \cite[Definition~1]{LMR}. Applying
\cite[Theorem~3]{LMR} with $G=\{1\}$ and using the polynomial bound
on $\delta_m(A)$, we obtain
\[
 1\leq \dim_F C
   \leq \limsup_{m\to\infty}\sqrt[m]{\delta_m(A)}
   \leq 1.
\]
Hence all the semisimple entries in the chosen evaluation belong
to a single component $D_i=Fe_i$, where $e_i$ is an even idempotent.
If there is no one-dimensional component, it follows that
$\chi_n^\delta(A)=0$ for every $n\geq s$.  

Fix Grassmann generators $\xi_1,\ldots,\xi_{s-1}$ and let
$E^{(s-1)}$ be the unitary subalgebra they generate. Put
\[
 N=(E^{(s-1)}_{\bar0}\otimes J_{\bar0})\dotplus(E^{(s-1)}_{\bar1}\otimes J_{\bar1}),\qquad W_i=F(1\otimes e_i)\vs N
\]
for each one-dimensional component $D_i=Fe_i$. Each $W_i$ is a
finite-dimensional subalgebra of $E(D)$, and $N$ is an ideal of
$W_i$ with $N^s=\{0\}$.

We now modify the chosen evaluation so that all its entries lie in
$W_i$. Let $j_1<\cdots<j_\ell$ be the positions of the odd
Grassmann factors. Since $Fe_i$ is even, each $d_{j_a}$ belongs
to $J$, and hence $\ell\leq s-1$. Set $\widehat g_{j_a}=\xi_a$
for $1\leq a\leq\ell$ and $\widehat g_j=1$ at every other position.
When the Grassmann factors of a word are put in variable order,
only interchanges of two odd factors contribute a minus sign.
The odd positions are the same in both evaluations, so each word
contributes the same signed product of the $d_j$ as before.
Consequently,
\[
 f(\widehat g_1\otimes d_1,\ldots,\widehat g_n\otimes d_n)
    =(\xi_1\cdots\xi_\ell)\otimes v\neq 0,
\]
since the $\xi_a$ are distinct and $v\neq 0$.   In this evaluation
every semisimple entry is a scalar multiple of $1\otimes e_i$,
and every radical entry belongs to $N$. Thus every nonzero class
in $\Delta_n(A)$, for $n\geq s$, has a nonzero evaluation on some
$W_i$.
\end{proof}

 For a partition $\mu=(\mu_1,\ldots,\mu_\ell)$, write
$|\mu|=\mu_1+\cdots+\mu_\ell$ for its size. For the empty partition,
set $|\varnothing|=0$.

\begin{theorem}\label{thm:polynomial-cocharacters}
Let $A$ be an associative PI-algebra over a field $F$ of
characteristic zero, and let $k\geq0$ be an integer. The following
conditions are equivalent.
\begin{enumerate}
\item $\delta_n(A)=O(n^k)$.
\item There exist an integer $N\geq 2k$ and nonnegative integers
$z_\mu$, indexed by the partitions $\mu$ with $|\mu|\leq k$, such
that, for every $n\geq N$, the proper central cocharacter of $A$
has the decomposition
\begin{equation}\label{eq:polynomial-cocharacter-form}
 \chi_n^\delta(A)
 =\sum_{r=0}^{k}\ \sum_{\mu\vdash r}
   z_\mu\,\chi_{(n-r,\mu)}.
\end{equation}
For each $\mu\vdash r$ with $0\leq r\leq k$, the coefficient
$z_\mu$ is the common value of $m_{(n-r,\mu)}^\delta$ for
all $n\geq N$.

\item For all sufficiently large $n$ and every $\lambda\vdash n$,
      $m_\lambda^\delta(A)>0$ implies $n-\lambda_1\leq k$.

\end{enumerate}
\end{theorem}

\begin{proof}

Assume that $\delta_n(A)=O(n^k)$. Since extension of scalars preserves the cocharacter multiplicities, we may assume that $F$
is algebraically closed. If $A=\{0\}$, then \textup{(2)} holds with all coefficients zero. Otherwise, by \cite[Corollary~4.8.4]{GZbook}, there exists a finite-dimensional
$F$-superalgebra $D$ such that $\Id_F(A)=\Id_F(E(D))$.
Replacing $A$ by $E(D)$, we write
\[
 D=(D_1\oplus\cdots\oplus D_h)\dotplus J,\qquad J^s=\{0\},\quad s\geq2,
\]
where $J=J(D)$ and the $D_i$ are the graded-simple algebras.

{ Fix} $n\geq s$.
Now let $\lambda\vdash n$ with $m_\lambda^\delta>0$. By \eqref{eq:central-column-alternation}, there is a multilinear central nonidentity $f_\lambda$ alternating in the variables of each column of a tableau of shape $\lambda$. { By Lemma~\ref{lem:polynomial-cocharacters-finite-evaluations},
$f_\lambda$ has} a nonzero evaluation on some $W_i{ =F(1\otimes e_i)\vs N}$. By multilinearity, we may take each entry to be either $1\otimes e_i$ or an element of $N$. Two occurrences of $1\otimes e_i$ in the same column would make the evaluation zero. Since the diagram has $\lambda_1$ columns,
at most $\lambda_1$ entries can be $1\otimes e_i$. The remaining entries lie in $N$, and there are at most $s-1$ of them because $N^s=\{0\}$. Therefore, $n-\lambda_1\leq s-1.$

Write $\lambda=(n-r,\mu)$, where $r=n-\lambda_1$ and $\mu\vdash r$.
For each fixed $\mu$, Remark \ref{rem:degree-fixed-partition} gives
$d_{(n-r,\mu)}=\Theta(n^r)$. Whenever this character occurs, its
degree is at most $\delta_n(A)$. Thus, if $r>k$, it can occur only
in finitely many degrees, since $\delta_n(A)=O(n^k)$. There are
only finitely many partitions $\mu$ with $|\mu|\leq s-1$, so for
all sufficiently large $n$ we have
\[
 \chi_n^\delta(A)
   =\sum_{r=0}^{k}\ \sum_{\mu\vdash r}
      m_{(n-r,\mu)}^\delta\,\chi_{(n-r,\mu)}.
\]

It remains to prove that, for each such partition \(\mu\vdash r\), the multiplicity of \(\chi_{(n-r,\mu)}\) is constant for all sufficiently large \(n\). As in the proof of \cite[Theorem~3]{Gordienko2008}, we keep the
partition $\mu$ fixed and let the first row of the Young diagram grow. Fix $\mu\vdash r$. For each sufficiently large $n$, take a Young
tableau of shape $(n-r,\mu)$ and add a box labeled $n+1$ at the end
of its first row. The new tableau has shape $(n-r+1,\mu)$.
We construct an injective map from the proper central multiplicity
space associated with the original tableau to the one associated
with the new tableau.\black

Fix $\mu\vdash r$ and write $n=p+r$, with $p\geq\max\{r,s\}$.
Let $T$ be a tableau of shape $(p,\mu)$ whose first row contains
$1,\ldots,p$, and let $e_T$ be the corresponding essential idempotent. The image under $e_T$ of each irreducible summand of shape $(p,\mu)$
is one-dimensional, and $e_T$ annihilates every irreducible summand of a different shape \cite[Lemma~1]{Gordienko2008}. Hence
$m^\delta_{(p,\mu)}(A)=\dim_F e_T\Delta_n(A).$

Every class in this image has a representative $f=e_Th$, with
$h\in P_n\cap\Idz(A)$, so $f$ is symmetric in $x_1,\ldots,x_p$. 

On each $W_i$, write $e=1\otimes e_i$. Since $N$ is an ideal of $W_i$, the decomposition \eqref{decompositionofA} with respect to $e$
restricts to $N$. Choose a basis of each such component of $N$. Their union is a basis $\mathcal B_i$ of $N$  and $\{e\}\cup\mathcal B_i$ is a basis of $W_i$. Since $N^s=\{0\}$, any
nonzero basis evaluation has at most $s-1$ radical entries. 

Fix $r$ and put $d=\dim_F N$. Since $N^s=\{0\}$, a basis evaluation
of $f$ on $W_i$ vanishes whenever at least $s$ entries belong to $N$.
If exactly $j<s$ of the first $p$ entries belong to $\mathcal B_i$,
then all the other entries in those positions are equal to $e$.
By symmetry in the first $p$ variables, we may move the $j$ radical
entries to the first $j$ positions without changing the value of $f$.
It therefore suffices to consider evaluations of the form
\[
 f(u_1,\ldots,u_j,\underbrace{e,\ldots,e}_{p-j},
   b_1,\ldots,b_r),
 \qquad
 u_a\in\mathcal B_i,\quad b_a\in\{e\}\cup\mathcal B_i.
\]
For each $j$, there are at most $d^j$ choices for the radical entries
and $(d+1)^r$ choices for the ordered list $(b_1,\ldots,b_r)$.
Thus at most
\[
 C=(d+1)^r\sum_{j=0}^{s-1}d^j
\]
evaluations are needed on each $W_i$, independently of $p$. For each $i$, let $C_i\leq C$ be the number of tuples chosen in $W_i^n$.
Since $W_i$ is a subalgebra, the value of $f$ at each of these tuples
belongs to $W_i$. Recording these values for all $i$ gives a linear map
\[
\Phi:e_T\Delta_n(A)\longrightarrow\bigoplus_i W_i^{\oplus C_i}.
\]
The map is well defined because every identity of $A$ vanishes on
each $W_i$.

To prove injectivity, suppose that $\Phi(\overline{f})=0$. Then $f$ vanishes
on the chosen tuples in each $W_i^n$. By symmetry in the first $p$
variables and multilinearity, it vanishes on every tuple in each
$W_i^n$. Lemma~\ref{lem:polynomial-cocharacters-finite-evaluations} shows that
every nonzero class in $\Delta_n(A)$ has a nonzero evaluation on some
$W_i$. Hence $\overline{f}=0$, and $\Phi$ is injective.

Taking dimensions gives
\[
\dim_F e_T\Delta_n(A)
\leq \sum_i C_i\dim_F W_i
\leq C\sum_i\dim_F W_i.
\]
\black
The right-hand side is independent of $p$. It remains to show that, for each fixed $\mu$ and all sufficiently large $p$, adding a box at the end of the first row gives  $m^\delta_{(p,\mu)}(A)\leq m^\delta_{(p+1,\mu)}(A).$

Together with the uniform bound above, this will imply that $m^\delta_{(p,\mu)}(A)$ is eventually constant, since a bounded nondecreasing sequence of integers can increase strictly only
finitely many times.

Let $T^+$ be obtained from $T$ by adjoining $n+1$ at the end of the
first row. Define
\[
 D_{x_{n+1}} f=\sum_{j=1}^{n}
 f(x_1,\ldots,x_{j-1},x_{n+1}x_j,x_{j+1},\ldots,x_n).
\]
Each substitution preserves central polynomials and identities of $A$. 
Let $S_n$ act on $x_1,\ldots,x_n$ and fix $x_{n+1}$. For each $\sigma\in S_n$,
applying $\sigma$ to the $j$th summand of $D_{x_{n+1}}f$ gives the
$\sigma(j)$th summand of $D_{x_{n+1}}(\sigma\cdot f)$. Hence $\sigma\cdot(D_{x_{n+1}}f)=D_{x_{n+1}}(\sigma\cdot f).$

Identify \(R_T\) with the subgroup of \(R_{T^+}\) fixing \(n+1\). Since the first row of \(T^+\) contains \(1,\ldots,p,n+1\), each \(\sigma\in R_{T^+}\) either fixes \(n+1\) or sends it to some \(a\in\{1,\ldots,p\}\). In the latter case, \((a\,\,n+1)\sigma\) fixes \(n+1\), so \(\sigma\in(a\,\,n+1)R_T\). These cosets are disjoint because the image of \(n+1\) is different in each one. Thus
\[
R_{T^+}
=R_T\cup\left(\bigcup_{a=1}^{p}(a\,\,n+1)R_T\right).
\]

Summing over the cosets in the preceding decomposition and using
\eqref{essentialidempotent}, we obtain
\[
\begin{aligned}
a_{T^+}
=\sum_{\rho\in R_T}\rho
  +\sum_{a=1}^{p}\sum_{\rho\in R_T}(a\,\,n+1)\rho=a_T+\sum_{a=1}^{p}(a\,\,n+1)a_T
=\left(1+\sum_{a=1}^{p}(a\,\,n+1)\right)a_T
 =\gamma_Ta_T,
\end{aligned}
\]
where $\gamma_T=1+\sum_{a=1}^{p}(a\,\,n+1)$.
The new box is alone in its column, so the column group of $T^+$
consists exactly of the permutations in $C_T$ extended to fix $n+1$.
Their signs are unchanged, so $b_{T^+}=b_T$. Therefore
\[
e_{T^+}=a_{T^+}b_{T^+}=\gamma_Ta_Tb_T=\gamma_Te_T.
\]\black

Since $D_{x_{n+1}}$ preserves central polynomials and identities,
it induces a linear map from $\Delta_n(A)$ to $\Delta_{n+1}(A)$.
We may therefore define $ U_T:e_T\Delta_n(A)\rightarrow e_{T^+}\Delta_{n+1}(A)$ given by $$U_T(f)=e_{T^+}D_{x_{n+1}}f.$$

To prove injectivity, take $0\ne f=e_Th$ and put $g=a_Tf$.
For every $\rho\in R_T$, we have $\rho a_T=a_T$, so $\rho f=f$.
Hence $g=|R_T|f\ne0$, and $g$ is symmetric in the first row.
Moreover, $e_Tf=e_T^2h=h_\lambda f$. Since
$e_{T^+}=\gamma_Te_T$ and $D_{x_{n+1}}$ commutes with $e_T$, we get
\[
\begin{aligned}
 U_T(f)
 =\gamma_Te_TD_{x_{n+1}}f
  =\gamma_TD_{x_{n+1}}(e_Tf)=h_\lambda\gamma_TD_{x_{n+1}}f
  =\frac{h_\lambda}{|R_T|}\gamma_TD_{x_{n+1}}g.
\end{aligned}
\]
Since $h_\lambda/|R_T|\ne0$, it suffices to exhibit a nonzero
evaluation of $\gamma_TD_{x_{n+1}}g$.

{ By Lemma~\ref{lem:polynomial-cocharacters-finite-evaluations},}
$g$ has a nonzero evaluation { on some $W_i$. By multilinearity, we may
choose its entries from $\{e\}\cup\mathcal B_i$.} Recall that $\mathcal B_i$ is a basis of $N$ chosen from its
components in (\ref{decompositionofA}) relative to $e$. Since $e^2=e$, we have
\[
 eb\in\{0,b\}\quad\text{and}\quad be\in\{0,b\}
 \qquad\text{for all } b\in\{e\}\cup\mathcal B_i.
\]
Among all tuples $(w_1,\ldots,w_n)\in(\{e\}\cup\mathcal B_i)^n$
such that $g(w_1,\ldots,w_n)\ne0$, choose one minimizing the
number of entries in $\mathcal B_i$ among the first $p$ positions.
Denote this minimum by $j$ and put $v=g(w_1,\ldots,w_n)\ne0$.
Every basis evaluation of $g$ on $W_i$ with fewer than $j$ radical
entries among the first $p$ arguments therefore vanishes.
Since $N$ is an ideal with $N^s=\{0\}$, a word evaluated with at
least $s$ entries in $N$ vanishes. Thus $j\leq s-1<p$.

Extend the evaluation by setting $x_{n+1}=e$. The term $1$ in
$\gamma_T$ contributes $D_{x_{n+1}}g$, whose $\ell$th summand
has value
\[
 g(w_1,\ldots,w_{\ell-1},ew_\ell,w_{\ell+1},\ldots,w_n).
\]
This value is $0$ if $ew_\ell=0$ and $v$ if $ew_\ell=w_\ell$.
Since $j<p$, some $\ell\leq p$ has $w_\ell=e$. For this index
the summand has value $v$, because $e^2=e$.

Now fix $1\leq a\leq p$. To evaluate the $\ell$th summand of
$(a\,\,n+1)D_{x_{n+1}}g$, we exchange $w_a$ with the last entry
$e$ and then multiply the resulting $\ell$th entry on the left
by $w_a$.

\begin{enumerate}
\item[$\bullet$] \emph{Case $w_a=e$.}
The transposition exchanges two copies of $e$, so the extended
tuple is unchanged. For every $\ell$, the summand has the same
value as the $\ell$th summand of $D_{x_{n+1}}g$ computed above,
which is either $0$ or $v$.

\item[$\bullet$] \emph{Case $w_a\in N$.}
Here $w_a\in\mathcal B_i$. Since $N$ is an ideal of $W_i$, we
have $w_aw_\ell\in N$ for every $\ell$.

\begin{enumerate}
\item[(1)] \emph{$\ell=a$.} The value is
$g(w_1,\ldots,w_{a-1},w_ae,w_{a+1},\ldots,w_n).$
It is $0$ if $w_ae=0$ and $v$ if $w_ae=w_a$. 

\item[(2)] \emph{$\ell>a$.} The value is
\[
 g(w_1,\ldots,w_{a-1},e,w_{a+1},\ldots,w_{\ell-1},
   w_aw_\ell,w_{\ell+1},\ldots,w_n).
\]
\begin{enumerate}  
\item[(2.1)] \emph{$\ell\leq p$ and $w_\ell=e$.}
If $w_ae=0$, the summand vanishes by multilinearity. If
$w_ae=w_a$, the entries in positions $a$ and $\ell$ are
interchanged within the first row. The value is $v$ by symmetry
in $x_1,\ldots,x_p$. 

\item[(2.2)] \emph{$\ell\leq p$ and $w_\ell\in\mathcal B_i$,
or $\ell>p$.}
Expand $w_aw_\ell$ in the basis $\mathcal B_i$ and use
multilinearity. In each resulting basis evaluation, position
$a$ contains $e$. If $\ell\leq p$, position $\ell$ still
contains a radical entry. If $\ell>p$, the product occupies
a position below the first row. Thus each evaluation has
$j-1$ radical entries among the first $p$ arguments and
vanishes by the minimality of $j$.
\end{enumerate} 

\item[(3)] \emph{$\ell<a$.} The value is
$g(w_1,\ldots,w_{\ell-1},w_aw_\ell,w_{\ell+1},\ldots,w_{a-1},
   e,w_{a+1},\ldots,w_n).$ Since $\ell<a\leq p$, position $\ell$ lies in the first row.

\begin{enumerate}
\item[(3.1)] \emph{$w_\ell=e$.}
If $w_ae=0$, the summand vanishes by multilinearity. If
$w_ae=w_a$, the displayed tuple interchanges the original
entries in positions $\ell$ and $a$. The value is $v$ by
symmetry in the first row.

\item[(3.2)] \emph{$w_\ell\in\mathcal B_i$.}
Expanding $w_aw_\ell$ in $\mathcal B_i$ gives basis evaluations
in which position $\ell$ still contains a radical entry and
position $a$ contains $e$. Each has $j-1$ radical entries
among the first $p$ arguments and vanishes by the minimality
of $j$.
\end{enumerate}
\end{enumerate}
\end{enumerate}

Every summand of $\gamma_TD_{x_{n+1}}g$ evaluates to $0$ or $v$,
and at least one summand from $D_{x_{n+1}}g$ evaluates to $v$.
The sum is a positive integer multiple of $v$, which is nonzero
in characteristic zero. Hence $U_T(f)\ne0$, proving injectivity.

Taking dimensions gives
\[
 m^\delta_{(p,\mu)}(A)\leq m^\delta_{(p+1,\mu)}(A)\leq C\sum_i\dim_F W_i,
\] with an upper bound independent of $p$. Hence, this nondecreasing sequence of
integers stabilizes at some $z_\mu\in\mathbb Z_{\geq0}$.
Since only finitely many partitions $\mu$ satisfy $|\mu|\leq k$,
we may choose $n_0\geq 2k$ such that, for every $n\geq n_0$,
every constituent of $\chi_n^\delta(A)$ has at most $k$ boxes
below the first row and
$m^\delta_{(n-|\mu|,\mu)}(A)=z_\mu$ for every $\mu$ with $|\mu|\leq k$. This proves (2).

\smallskip
\noindent $(2)\Rightarrow(3)$. In
\eqref{eq:polynomial-cocharacter-form}, every constituent is
indexed by a partition $(n-r,\mu)$ with $r\leq k$ boxes below
the first row.

\smallskip
\noindent $(3)\Rightarrow(1)$. Since $\Delta_n(A)$ is a subquotient
of the regular $FS_n$-module $P_n$, we have
$m_\lambda^\delta(A)\leq d_\lambda$. By \textup{(3)}, for all
sufficiently large $n$,
\[
 \delta_n(A)
 =\sum_{r=0}^k\sum_{\mu\vdash r}
    m_{(n-r,\mu)}^\delta(A)\,d_{(n-r,\mu)}
 \leq \sum_{r=0}^k\sum_{\mu\vdash r}d_{(n-r,\mu)}^2
 =O(n^{2k}),
\]
where the last estimate follows from
$d_{(n-r,\mu)}=O(n^r)$ for each fixed $\mu\vdash r$
by Remark~\ref{rem:degree-fixed-partition}. The implication \((1)\Rightarrow(2)\) has already been proved for every nonnegative integer. Applying it with \(2k\) gives eventual stabilization of the multiplicities. By (3), only the terms with \(r\leq k\) can contribute. Taking degrees therefore gives the bound \(O(n^k)\). \end{proof}

Finally, we obtain the asymptotic form proposed by Regev for proper central codimensions when the proper central exponent is one.

\begin{corollary}\label{cor:eventual-polynomial-proper-central}
Let $A$ be an associative PI-algebra over a field of characteristic
zero. If $\delta_n(A)=O(n^k)$ for some integer $k\geq 0$, then
$\delta_n(A)$ agrees with a polynomial $Q_A\in\mathbb{Q}[X]$ of
degree at most $k$ for all sufficiently large $n$.
In particular, if $\exp^\delta(A)=1$, then
$Q_A$ is nonzero.
\end{corollary}

\begin{proof}
Taking degrees in \eqref{eq:polynomial-cocharacter-form} gives
\[
 \delta_n(A)=\sum_{r=0}^{k}\ \sum_{\mu\vdash r}
                 z_\mu\,d_{(n-r,\mu)},
\] for all $n\geq N$. For fixed $\mu\vdash r$, the degree $d_{(n-r,\mu)}$ is a polynomial
in $n$ of degree $r$ with rational coefficients
\cite[Theorem~A]{Rasala}. Since the $z_\mu$ are independent of $n$,
the sum is a polynomial of degree at most $k$. If $\exp^\delta(A)=1$, the upper bound in \cite[Theorem~1]{GZ2019}
gives a polynomial bound on $\delta_n(A)$, and the exponent ensures
that $Q_A\ne0$. Its leading term gives the asserted asymptotic formula.
\end{proof}

As a corollary of the preceding theorem, we obtain the analogous result for central codimensions. In view of its importance, we state it as a theorem.

\begin{theorem}\label{cor:polynomial-central-cocharacters}
Let $A$ be an associative PI-algebra over a field $F$ of
characteristic zero, and let $k\geq0$ be an integer. The following
conditions are equivalent.
\begin{enumerate}
\item $c_n^z(A)=O(n^k)$.
\item There exist an integer $N\geq 2k$ and nonnegative integers
$w_\mu$, indexed by the partitions $\mu$ with $|\mu|\leq k$, such
that, for every $n\geq N$,
\[
 \chi_n^z(A)
 =\sum_{r=0}^{k}\ \sum_{\mu\vdash r}
   w_\mu\,\chi_{(n-r,\mu)}.
\]
For each $\mu\vdash r$ with $0\leq r\leq k$, the coefficient
$w_\mu$ is the common value of $m_{(n-r,\mu)}^z(A)$ for
all $n\geq N$.
\item For all sufficiently large $n$ and every $\lambda\vdash n$,
      $m_\lambda^z(A)>0$ implies $n-\lambda_1\leq k$.
\end{enumerate}
\end{theorem}

\begin{proof}
If $A$ is nilpotent, then $\chi_n^z(A)$ vanishes for all
sufficiently large $n$, so all three conditions hold with
$w_\mu=0$ for every $\mu$. Assume that $A$ is nonnilpotent.

 $(1)\Rightarrow(2)$. By
Corollary~\ref{cor:central-polynomial-comparison},
$\delta_n(A)\leq c_n(A)=O(n^{k+2})$. Thus
\cite[Theorem~7.2.2]{GZbook} gives an integer $q$ such that
$m_\lambda(A)>0$ implies $n-\lambda_1\leq q$. The same bound
holds for the constituents of $\chi_n^z(A)$, since
$m_\lambda^z(A)\leq m_\lambda(A)$.

For each fixed $\mu\vdash r$ with $k<r\leq q$,
Remark~\ref{rem:degree-fixed-partition} gives
$d_{(n-r,\mu)}=\Theta(n^r)$. This degree eventually exceeds
$c_n^z(A)$, so $m_{(n-r,\mu)}^z(A)=0$ for all sufficiently
large $n$. Since there are only finitely many such $\mu$,
every constituent of $\chi_n^z(A)$ has at most $k$ boxes
below the first row for all sufficiently large $n$.

Since $A$ is nonnilpotent and $c_n(A)$ is polynomially bounded,
we have $\exp(A)=1$. For each $\mu\vdash r$ with $r\leq k$,
let $a_\mu$ and $b_\mu$ be the eventual values of
$m_{(n-r,\mu)}(A)$ and $m_{(n-r,\mu)}^\delta(A)$, given by
\cite[Theorem~3]{Gordienko2008} and
Theorem~\ref{thm:polynomial-cocharacters}, respectively.
Then, for all sufficiently large $n$,
\[
 m_{(n-r,\mu)}^z(A)=a_\mu-b_\mu=:w_\mu.
\]
Since the set of partitions $\mu$ with $|\mu|\leq k$ is finite,
we may choose $N\geq2k$ such that these equalities and the bound
on the number of boxes below the first row hold for every
$n\geq N$. This proves \textup{(2)}.

$(2)\Rightarrow(3)$. Each constituent in the decomposition
in \textup{(2)} has at most $k$ boxes below the first row.

 $(3)\Rightarrow(1)$. Since $m_\lambda^z(A)\leq d_\lambda$,
by \textup{(3)} and Remark~\ref{rem:degree-fixed-partition}, we have
\[
 c_n^z(A)\leq \sum_{r=0}^{k}\sum_{\mu\vdash r}
 d_{(n-r,\mu)}^2=O(n^{2k}).
\]
Applying $(1)\Rightarrow(2)$ with $2k$ in place of $k$ gives
a decomposition with constant multiplicities. By \textup{(3)},
the coefficients corresponding to $r>k$ are zero. Taking degrees
in the resulting decomposition gives $c_n^z(A)=O(n^k)$.
\end{proof}

Applying the argument of Corollary~\ref{cor:eventual-polynomial-proper-central} to the cocharacter decomposition in
Theorem~\ref{cor:polynomial-central-cocharacters} gives the following result.

\begin{corollary}\label{cor:eventual-polynomial-central}
Let $A$ be an associative PI-algebra over a field of characteristic
zero. If $c_n^z(A)=O(n^k)$ for some integer $k\geq 0$, then there
exists a polynomial $Q_A^z\in\mathbb{Q}[X]$ of degree at most $k$
such that $c_n^z(A)=Q_A^z(n)$ for all sufficiently large $n$. In particular, if $\exp^z(A)=1$,
then $Q_A^z(n)$ is nonzero.
\end{corollary}

Regev~\cite{Regev2016} conjectured that the quotient of the central codimensions to the ordinary codimensions converges for full matrix algebras and suggested that the same holds for other algebras. Berele and Regev~\cite{BR2018} proved the conjecture for full matrix
algebras.

\begin{corollary}\label{cor:regev-ratio}
Let $A$ be a nonnilpotent associative PI-algebra over a field of
characteristic zero. If the ordinary codimensions of $A$ are
polynomially bounded, then there exists $\alpha_A\in\mathbb{Q}\cap[0,1]$
such that $\lim_{n\to\infty}\frac{c_n^z(A)}{c_n(A)}=\alpha_A.$
Moreover, if $c_n^z(A)>0$ for infinitely many $n$, then
$c_n^z(A)/c_n(A)\sim Cn^{-j}$ for some $C\in\mathbb{Q}_{>0}$
and $j\in\{0,1,2\}$.
\end{corollary}

\begin{proof}
Both $\delta_n(A)$ and $c_n^z(A)$ inherit the polynomial bound on $c_n(A)$. By Corollaries~\ref{cor:eventual-polynomial-proper-central}
and~\ref{cor:eventual-polynomial-central} and \eqref{eq:sum}, we have
\[
 \frac{c_n^z(A)}{c_n(A)}
 =\frac{Q_A^z(n)}{(Q_A^z+Q_A)(n)}
\]
for all sufficiently large $n$. The denominator is positive since
$A$ is nonnilpotent. If $Q_A^z=0$, the quotient is eventually zero.
Otherwise, Corollary~\ref{cor:central-polynomial-comparison} gives
\[
 j=\deg(Q_A^z+Q_A)-\deg Q_A^z\in\{0,1,2\}.
\]
Taking leading terms gives $c_n^z(A)/c_n(A)\sim Cn^{-j}$, where
$C\in\mathbb Q_{>0}$ is the ratio of the leading coefficients.
The limit is $C$ if $j=0$ and $0$ if $j>0$. It lies in $[0,1]$
since $0\leq c_n^z(A)\leq c_n(A)$.
\end{proof}

\subsection*{Use of artificial intelligence} The authors used ChatGPT (OpenAI) to find relevant references, fix grammar and help with proofreading. The authors are fully responsible for all parts of the manuscript.

\black

\end{document}